\documentclass[11pt,oneside,reqno]{article}
\usepackage[margin=1.3in]{geometry}
\usepackage{amsmath,amssymb,amsthm,mathtools}
\usepackage{graphicx}
\usepackage{titlesec}
\usepackage[authoryear,round]{natbib}
\usepackage{doi}
\usepackage{hyperref}
\hypersetup{colorlinks=true,citecolor=blue,urlcolor=blue,linkcolor=blue}
\hypersetup{pdftitle={The rounding length of the planar random-bond Potts model},pdfauthor={Zi-Yao Su, Xiuqi Sun},pdfsubject={}}
\numberwithin{equation}{section}
\theoremstyle{plain}
\newtheorem{theorem}{Theorem}[section]
\newtheorem{proposition}{Proposition}[section]
\newtheorem{lemma}{Lemma}[section]
\newtheorem{corollary}{Corollary}[section]
\theoremstyle{definition}
\newtheorem{remark}{Remark}[section]
\newcommand{\E}{\mathbb E}
\newcommand{\PP}{\mathbb P}
\newcommand{\R}{\mathbb R}
\newcommand{\Z}{\mathbb Z}
\newcommand{\N}{\mathbb N}
\newcommand{\one}{\mathbf 1}
\newcommand{\eps}{\varepsilon}
\newcommand{\ph}{\varphi}
\newcommand{\Var}{\operatorname{Var}}
\newcommand{\Cov}{\operatorname{Cov}}
\newcommand{\midp}{\operatorname{mid}}
\newcommand{\diam}{\operatorname{diam}}
\allowdisplaybreaks[4]
\renewcommand{\le}{\leqslant}

\renewcommand{\ge}{\geqslant}

\makeatletter
\renewcommand\section{\@startsection {section}{1}{\z@}%
{-3.5ex \@plus -1ex \@minus -.2ex}%
{1.3ex \@plus.2ex}%
{\center\small\sc\mathversion{bold}}}

\def\subsection#1{\@startsection {subsection}{2}{0pt}%
{-3.5ex \@plus -1ex \@minus -.2ex}%
{1ex \@plus.2ex}%
{\bf\mathversion{bold}}{#1}}

\def\subsubsection#1{\@startsection{subsubsection}{3}{0pt}%
{\medskipamount}%
{-10pt}%
{\normalsize\itshape}{\kern-2.2ex. #1.}}

\makeatother
\begin{document}

\title{The rounding length of the planar random-bond Potts model}
\author{Zi-Yao Su$^*$, Xiuqi Sun$^\dagger$}
\date{\it The Chinese University of Hong Kong$^*$, Tongji University$^\dagger$ \\[2ex]}
\maketitle

\begin{abstract}
Consider the square-lattice random-cluster model with fixed $q>4$ and edge activities $\sqrt q\,e^{\eps U_e}$, where the marks are i.i.d.\ with a symmetric, nondegenerate law $\nu$ having an exponential moment. Let $\xi_a$ be the first square radius at which the disorder-averaged wired--free density gap at a central bond is at most $a$, and let $\Delta_*$ be the pure infinite-volume gap. For every fixed $a\in(0,\Delta_*)$, we prove
\[
 c_{q,\nu}\eps^{-4/3}\le \log\xi_a(\eps)\le C_{q,\nu,a}\eps^{-4/3}
 \qquad(\eps\downarrow0).
\]
All fixed interior density thresholds give comparable lengths. For a sufficiently small fixed crossing threshold and a suitable fixed microscopic cutoff, the first free square-crossing scale is also comparable to $\xi_a$. For squares of radius $R$ with bond set $E_R$, the centered wired--free log partition-function difference in a common environment, normalized by $\eps\sqrt{|E_R|}$, converges to a Gaussian limit as $R\to\infty$ and $\eps\downarrow0$ with $R/\xi_a\to0$, and tends to zero in $L^2$ when $R/\xi_a\to\infty$. The first radius at which its variance is at most a fixed interior threshold is again of the same order as $\xi_a$. The proof of the scale estimate combines an adaptive polygon construction with Fortuin--Kasteleyn interface repair and a pure-model perimeter estimate.
\end{abstract}



\section{Introduction}

At the critical activity $\sqrt q$ of the square-lattice random-cluster model~\citep{BD2012}, the wired and free states coexist for $q>4$: the wired state percolates, while connectivities in the free state decay exponentially~\citep{DGHMT2021}. In particular, the probability that a central bond is open depends on the boundary condition even in the infinite-volume limit. For integer $q$, these states correspond to the ordered and disordered Potts phases. When weak independent perturbations are added to the bond activities, how large must a finite square be for the disorder-averaged wired--free difference at a central bond to fall to a prescribed level?

Fix $q>4$ and assign to each bond $e$ the activity $v_e=\sqrt q\,e^{\eps U_e}$, where the marks $(U_e)$ are i.i.d.\ with a nondegenerate law $\nu$ that is symmetric about zero and has an exponential moment. We write $\E$ for expectation over the marks and set $\sigma^2=\E U_e^2$. Planar duality reverses the signs of the marks and preserves their joint law.

For each integer $R\ge1$, let $\Lambda_R=[-R,R]^2\cap\Z^2$, let $E_R$ be its nearest-neighbor edge set, and fix $e_0=\{(0,0),(1,0)\}$. Let $X_e$ be the indicator that $e$ is open, and write $\ph_{\Lambda_R,\eps U}^f$ and $\ph_{\Lambda_R,\eps U}^w$ for the free and wired Fortuin--Kasteleyn (FK) measures with these activities. Both measures use the same environment and are normalized at fixed marks. We study the central bond-density gap and its threshold length,
\[
 \begin{aligned}
 \Delta_R(\eps)
 &=\E\bigl[\ph_{\Lambda_R,\eps U}^w(X_{e_0})
             -\ph_{\Lambda_R,\eps U}^f(X_{e_0})\bigr],\\
 \xi_a(\eps)
 &=\inf\{R\in\N:R\ge1,\ \Delta_R(\eps)\le a\}.
 \end{aligned}
\]

Let $\Delta_*=\lim_{R\to\infty}\Delta_R(0)>0$ be the pure infinite-volume gap. Theorem~\ref{thm:rounding} shows that, for every fixed $a\in(0,\Delta_*)$ and all sufficiently small $\eps>0$,
\[
 c_{q,\nu}\eps^{-4/3}
 \le \log\xi_a(\eps)
 \le C_{q,\nu,a}\eps^{-4/3}.
\]
Square crossings provide an alternative characterization of this length: for a left-to-right crossing of $\Lambda_r$ under free boundary conditions on $\Lambda_{2r}$, the first radius beyond a suitable fixed microscopic cutoff at which its disorder-averaged probability reaches a sufficiently small fixed threshold is comparable to $\xi_a$ (Theorem~\ref{thm:crossing}). The same theorem shows that all fixed interior density thresholds give comparable lengths and identifies a deterministic radius of this order at which the averaged crossing probability is bounded away from zero.

Along sequences with $R\to\infty$, $\eps\downarrow0$, and $R\le\exp(b\eps^{-4/3})$ for a suitable fixed $b>0$, Theorem~\ref{thm:energy-expansion} identifies the order-$\eps^2$ decrease of $\Delta_R(\eps)$ from the pure gap $\Delta_R(0)$ at the same radius, with a coefficient given in terms of the sum of bond covariances in the pure free state.

The same length separates two fluctuation regimes for the boundary free-energy difference. Let $Z_{\Lambda_R,\eps U}^f$ and $Z_{\Lambda_R,\eps U}^w$ denote the corresponding partition functions, evaluated in the same environment, and set $F_R=\log Z_{\Lambda_R,\eps U}^w-\log Z_{\Lambda_R,\eps U}^f$. For each fixed $a\in(0,\Delta_*)$, as $R\to\infty$ and $\eps\downarrow0$, Theorem~\ref{thm:fluctuations} gives
\[
 \begin{aligned}
 \frac{F_R-\E F_R}{\eps\sqrt{|E_R|}}
 &\xrightarrow{\mathrm d}\mathcal N(0,\sigma^2\Delta_*^2),
 &\qquad R/\xi_a(\eps)&\to0,\\
 \frac{F_R-\E F_R}{\eps\sqrt{|E_R|}}
 &\xrightarrow{L^2}0,
 &\qquad R/\xi_a(\eps)&\to\infty.
 \end{aligned}
\]
In the two regimes, the variance of this normalized difference converges to $\sigma^2\Delta_*^2$ and $0$, respectively. The first radius at which this variance is at most a fixed threshold in $(0,\sigma^2\Delta_*^2)$ is again comparable to $\xi_a$ (Corollary~\ref{cor:var-length}).

To measure the thermodynamic response, we shift all log activities by a common parameter $t$, setting $v_e(t)=\sqrt q\exp(t+\eps U_e)$. For fixed $a\in(0,\Delta_*)$, the thermodynamic half-width is the smallest $t>0$ for which the limiting bond density at $t$ exceeds that at $-t$ by at least $a$. Theorem~\ref{thm:width} shows that the logarithm of its reciprocal is asymptotic to $\log\xi_a$ as $\eps\downarrow0$.

We briefly recall the related literature. \citet{IW1979} compared the bulk disorder fluctuation in a region with the interface cost of changing its phase. For a prescribed square of side $L$ in two dimensions at disorder amplitude $\eps$, this gives a typical bulk fluctuation of order $\eps L$ against an interface cost of order $L$. Under their assumptions on the disorder, \citet{AW1989,AW1990} proved continuity of the thermodynamic density conjugate to the randomized parameter, with \citet[Theorem~4.1]{AW1990} allowing atomic disorder laws for positive-temperature ferromagnetic Potts models. At a self-dual point with continuous energy density, \citet{CS1999} proved that the spontaneous magnetization vanishes and the susceptibility diverges in the random-bond models they considered.

Monte Carlo studies of the eight-state random-bond Potts model observed the softening of the transition as a function of sample size~\citep{CFL1992,YGC1998}, while transfer-matrix studies examined the critical exponents at the disordered transition~\citep{CJ1997,JC1998}. For bimodal disorder, the large-$q$ interface analysis of \citet{CJ1997} predicts a crossover length of order $\exp(C/w^2)$ (corresponding to $\eps=w\log q$ in our parametrization when $U_e=\pm1$), and \citet[Section~III]{MAI2004} estimated a breakup length from trial droplets in the large-$q$ optimizing bond configuration. Our length $\xi_a$, by contrast, is defined from the Gibbs measure at fixed finite $q$. The finite-size bounds of \citet{CCFS1986} concern variation of a control parameter across a disordered transition; in defining $\xi_a$, we instead keep the activity law self-dual and vary the disorder amplitude.

The exponent $4/3$ also appears in the weak-field two-dimensional random-field Ising model. For Gaussian disorder, \citet{DW2023} established the scale $\exp(\Theta(\eps^{-4/3}))$ at zero temperature along with the corresponding upper bound at positive temperature. Matching lower bounds were proved at sufficiently low positive temperatures by \citet{DZ2024} and throughout the pure low-temperature phase by \citet{DHX2026}.

Earlier work on free-energy fluctuations treated extensive functions of random couplings~\citep{WA1990} and the free energy under a single boundary condition~\citep{Chatterjee2019}. Here we compare the wired and free log partition functions in a common environment.

We now outline the proof. For the upper bound on $\xi_a$, we use the polygon construction of \citet{DW2023} to compare the disorder gain from newly inspected bonds against the boundary free-energy cost. The argument applies at any fixed positive reference activity, for all $q>1$ and any nondegenerate law of the i.i.d.\ real marks (Theorem~\ref{thm:upper}).

The lower bound relies on phase coexistence at the pure self-dual point. We repair a specified FK loop and apply a signed permutation of the marks determined by its interior (related to configuration repair in the large-$n$ hexagonal-lattice loop $O(n)$ model~\citep{Loop2017} and to the joint transformation of spins and disorder in the random-field Ising model~\citep{DZ2024}). Although this signed permutation preserves the mark law, it changes the FK normalization. To compare probabilities before and after repair, we bound this change in terms of the loop perimeter. Combining that estimate with a pure-model perimeter bound produces circuits that shield the central bond from the boundary. These circuits give both the lower bound on $\xi_a$ and the second-order density response.

To compare the rounding and crossing lengths, we combine a finite-size criterion with circuit estimates to rule out early crossings, and then sum increments of the free central bond density across scales. For the fluctuation results, a resampling estimate~\citep{EfronStein1981,Steele1986} reduces the linearization error of $F_R$ to the mean square error in approximating the bond-density gaps.

Section~\ref{sec:results} states the model, notation, and main results in full, and Sections~\ref{sec:scale-proof}--\ref{sec:width-proof} contain the proofs.

\paragraph{Statement of AI use.} ChatGPT (OpenAI) was used to help organize the source manuscripts, draft mathematical exposition, and check arguments and bibliographic details.

\section{Model, notation, and main results}\label{sec:results}

An FK configuration~\citep{FK1972} in $\Lambda_R$ is a set $\omega\subseteq E_R$ of open edges. For a real parameter $q>4$ and log-activity shifts $h=(h_e)$, the FK measure is
\[
 \ph_{\Lambda_R,h}^b(\omega) = \frac{q^{k_b(\omega)}}{Z_{\Lambda_R,h}^b}\prod_{e\in\omega} v_e,
 \qquad v_e = \sqrt{q}\,e^{h_e},
\]
where $Z_{\Lambda_R,h}^b$ is the partition function and $k_b(\omega)$ counts the components of $\omega$, including isolated vertices: for free boundary conditions ($b=f$) we count components in the square, and for wired boundary conditions ($b=w$) we first identify its boundary vertices.

For integer $q$, the Edwards--Sokal coupling~\citep{ES1988} gives the ferromagnetic Potts model with $v_e=e^{\beta J_e}-1$, where $\beta$ is the inverse temperature and $J_e$ is the coupling. We write $p_e=v_e/(1+v_e)$ for the FK edge parameter.

Set $h_e=\eps U_e$. Unless stated otherwise, the marks $(U_e)$ are i.i.d.\ with a nondegenerate law $\nu$ symmetric about zero such that $\E e^{\kappa|U|}<\infty$ for some $\kappa>0$, where $U$ has law $\nu$. We write $\PP$ and $\E$ for probability and expectation over the marks, and set $\sigma^2=\E U^2$. Both boundary conditions share the same environment, and each FK measure is normalized at fixed marks before taking the disorder average. Planar duality sends $v_e$ to $q/v_e$, or equivalently $U_e$ to $-U_e$, and preserves the disorder law.

For a finite domain $D$ and log-activity shifts $h$, define the bond-density gap at fixed activities by
\[
 d_D(e;h)=\ph^w_{D,h}(X_e)-\ph^f_{D,h}(X_e).
\]
We identify each lattice box with its induced graph. The central gap defined in the Introduction is $\Delta_R(\eps)=\E d_{\Lambda_R}(e_0;\eps U)$, which is nonincreasing in $R$ by domain monotonicity. Write $\ph_0^f$ and $\ph_0^w$ for the infinite-volume pure critical states, whose one-edge density gap is $\Delta_*$. For $q>4$ these two states are distinct~\citep{DGHMT2021}. If their one-edge marginals agreed, lattice symmetry and an ordered coupling would force equality on every edge almost surely, so $\Delta_*>0$.

For $1\le q\le 4$, the two pure critical states coincide~\citep{DST2017}. In the homogeneous model with $1<q\le 4$, \citet[Definition~1.5]{DM2022} use the same one-edge wired--free difference to define the boundary mixing rate.

We take $\inf\emptyset=+\infty$. Throughout, positive constants $c,C$ may vary from line to line and depend on $q$ and $\nu$, with dependence on other fixed parameters indicated where needed. All such constants are uniform in the radii and disorder amplitudes under consideration. We write $f\asymp g$ when the ratio $f/g$ is bounded above and below by positive constants.

\begin{theorem}\label{thm:rounding}
Fix $q>4$ and assume the mark law specified above. For every fixed $a\in(0,\Delta_*)$ and all sufficiently small $\eps>0$,
\begin{equation}\label{eq:scale}
 c_{q,\nu}\eps^{-4/3} \le \log\xi_a(\eps) \le C_{q,\nu,a}\eps^{-4/3}.
\end{equation}
\end{theorem}

Let $H_r$ denote the event that an open path in $\Lambda_r$ joins its left and right sides, and set
\[
 h_r = h_r(\eps) = \E\ph_{\Lambda_{2r},\eps U}^f(H_r),
 \qquad
 \zeta_\delta(\eps) = \inf\{r\in\N : r\ge R_0,\, h_r \ge \delta\},
\]
where $R_0=R_0(q,\delta)$ is a fixed cutoff chosen so that $h_r(0)<\delta/4$ for all $r\ge R_0$. Such a cutoff exists by exponential decay in the pure free state. Since $h_1(\eps)\to h_1(0)>0$ as $\eps\downarrow 0$, a sufficiently small threshold $\delta$ could otherwise be reached at $r=1$.

\begin{theorem}\label{thm:crossing}
For each fixed $a\in(0,\Delta_*)$, there exists $d_a>0$ with the following property. Fix $\delta\in(0,d_a]$ and any cutoff $R_0$ as above. Then, for all sufficiently small $\eps>0$,
\begin{equation}\label{eq:crossing-comp}
 c_{a,\delta}\xi_a \le \zeta_\delta \le \xi_a .
\end{equation}
In particular, $\log\zeta_\delta\asymp_{q,\nu,a,\delta}\eps^{-4/3}$.
Moreover, there exists a deterministic integer $r\in[c_a\xi_a,\xi_a]$ such that
\[
 h_r \ge d_a,
 \qquad
 \PP\bigl\{\ph_{\Lambda_{2r},\eps U}^f(H_r) \ge d_a/2\bigr\} \ge d_a/2.
\]
Consequently, for any fixed $a_1,a_2\in(0,\Delta_*)$,
\[
 \xi_{a_1}(\eps)\asymp_{q,\nu,a_1,a_2}\xi_{a_2}(\eps)
 \qquad(\eps\downarrow0).
\]
\end{theorem}

\begin{corollary}\label{cor:spin}
For any integer $q\ge 5$, let $s_R$ be the disorder-averaged difference between the probabilities that the endpoints of $e_0$ have the same spin under monochromatic and free boundary conditions on $\Lambda_R$. Put $p_* = \sqrt{q}/(1+\sqrt{q})$, and for $\theta\in(0,1)$ let $\xi_\theta^{\mathrm{spin}}$ be the first radius at which $s_R \le \theta \Delta_*/p_*$. Then, for every fixed $\theta\in(0,1)$ and all sufficiently small $\eps>0$,
\[
 c_\theta\xi_{\theta \Delta_*} \le \xi_\theta^{\mathrm{spin}} \le C_\theta\xi_{\theta \Delta_*}.
\]
\end{corollary}

Next we state the second-order expansion for the central bond-density gap.

\begin{theorem}\label{thm:energy-expansion}
Under the assumptions of Theorem~\ref{thm:rounding}, there exists $b = b(q,\nu) > 0$ such that along every sequence with $R\to\infty$, $\eps\downarrow 0$, and $R\le \exp(b\eps^{-4/3})$,
\begin{equation}\label{eq:energy-exp}
 \Delta_R(\eps) - \Delta_R(0) = -\sigma^2\Delta_*\,\chi_q^{\mathrm{bond}}\,\eps^2 + o(\eps^2),
\end{equation}
where
\[
 \chi_q^{\mathrm{bond}} = \sum_{e\in E(\Z^2)} \Cov_{\ph_0^f}(X_{e_0}, X_e) \in (0,\infty).
\]
In particular, $\Delta_R(\eps)\to \Delta_*$ along all such sequences.
\end{theorem}

The expansion~\eqref{eq:energy-exp} compares the disordered and pure gaps at the same radius $R$. Replacing $\Delta_R(0)$ by $\Delta_*$ leaves the second-order term unchanged precisely when $\Delta_R(0)-\Delta_*=o(\eps^2)$ along the sequence.

For the boundary free-energy difference $F_R$ introduced in the Introduction, set
\[
 V_R(\eps) = \frac{\Var(F_R)}{\eps^2 |E_R|},
\]
where the variance is taken over the marks. Differentiating the two log partition functions gives
\[
 \partial_{U_e}F_R=\eps\,d_{\Lambda_R}(e;\eps U),
 \qquad e\in E_R.
\]

\begin{theorem}\label{thm:fluctuations}
Under the assumptions of Theorem~\ref{thm:rounding}, fix $a\in(0,\Delta_*)$. As $\eps\downarrow 0$ and $R\to\infty$, the following limits hold in $L^2$ along every sequence in the indicated regime:
\begin{align}
 \frac{F_R - \E F_R}{\eps\sqrt{|E_R|}} - \frac{\Delta_*}{\sqrt{|E_R|}}\sum_{e\in E_R} U_e &\longrightarrow 0,
 \qquad R/\xi_a(\eps) \longrightarrow 0, \label{eq:fluc-below} \\*
 \frac{F_R - \E F_R}{\eps\sqrt{|E_R|}} &\longrightarrow 0,
 \qquad R/\xi_a(\eps) \longrightarrow \infty. \label{eq:fluc-above}
\end{align}
In the regime~\eqref{eq:fluc-below}, the centered, normalized log ratio converges to $\mathcal N(0,\sigma^2\Delta_*^2)$ in law and in $2$-Wasserstein distance, and $V_R(\eps)\to\sigma^2\Delta_*^2$. In the regime~\eqref{eq:fluc-above}, $V_R(\eps)\to0$.
\end{theorem}

\begin{corollary}\label{cor:var-length}
Under the assumptions of Theorem~\ref{thm:fluctuations}, fix $a\in(0,\Delta_*)$ and $\theta\in(0,\sigma^2\Delta_*^2)$. Define
\[
 r_\theta(\eps) = \inf\{R\in\N : R\ge 1,\, V_R(\eps)\le\theta\}.
\]
Then, for all sufficiently small $\eps>0$,
\[
 c_{a,\theta}\xi_a(\eps) \le r_\theta(\eps) \le C_{a,\theta}\xi_a(\eps).
\]
\end{corollary}

To measure the thermodynamic response, we assign to each edge the activity $v_e(t) = \sqrt{q}\exp(t + \eps U_e)$. The parameter $t$ shifts all log activities by the same amount; varying the temperature at fixed couplings $J_e$ generally shifts them by different amounts. Set
\[
 P_L^b(t) = \frac{\E\log Z_L^b(t)}{|E_L|},
 \qquad
 \rho_L^b(t) = \E\ph_{\Lambda_L,t+\eps U}^b(X_{e_0}),
\]
where $Z_L^b(t)$ is the FK partition function on $\Lambda_L$ with activities $v_e(t)$. In finite volume, $\rho_L^b(t)$ is the density at the central bond, while the pressure derivative averages the bond densities over the square:
\[
 (P_L^b)'(t)=\frac{1}{|E_L|}\sum_{e\in E_L}\E\ph_{\Lambda_L,t+\eps U}^b(X_e).
\]
The theorem below identifies their common thermodynamic limit with the derivative of the limiting pressure.

\begin{theorem}\label{thm:width}
Assume the hypotheses of Theorem~\ref{thm:rounding}. For $0<\eps\le 1$, the limit $P_\eps(t) = \lim_{L\to\infty} P_L^b(t)$ exists for all $t\in\R$ and is the same for both boundary conditions $b\in\{f,w\}$. Moreover, $P_\eps$ is continuously differentiable on $\R$, and its derivative $\rho_\eps(t)$ satisfies
\[
 \rho_L^f(t) \le \rho_\eps(t) \le \rho_L^w(t),
 \qquad
 \rho_\eps(t) + \rho_\eps(-t) = 1.
\]
For the weak-disorder estimate, fix $a\in(0,\Delta_*)$ and define
\[
 \Delta t_a(\eps) = \inf\{t>0 : \rho_\eps(t) - \rho_\eps(-t) \ge a\}.
\]
Then there exist constants $c_a,C_a>0$ such that for all sufficiently small $\eps>0$,
\begin{equation}\label{eq:width}
 c_a\eps \le \Delta t_a(\eps)\xi_a(\eps) \le C_a.
\end{equation}
In particular, as $\eps\downarrow 0$,
\[
 \log(1/\Delta t_a) = \log\xi_a + O_a(\log(1/\eps)),
 \qquad
 \frac{\log(1/\Delta t_a)}{\log\xi_a} \longrightarrow 1.
\]
\end{theorem}

\begin{remark}
(a) At fixed positive Gaussian field strength in the two-dimensional random-field Ising model, \citet{Chatterjee2018} bounded the disorder average of the maximal difference in single-site magnetization between boundary conditions by $O((\log\log n)^{-1/2})$, where $n$ is the distance to the boundary. Subsequent work proved power-law~\citep{AP2019} and exponential~\citep{AHP2020,DX2021} decay. These fixed-strength estimates complement the weak-field length bounds discussed in the Introduction. Related results include a zero-temperature lower bound for the random-field Potts model~\citep{Rigas2026} and bounds for spatial averages in low-dimensional systems with Gaussian disorder~\citep{DHP2024}.

(b) By Theorem~\ref{thm:crossing}, if $\eps^{4/3}\log\xi_a$ converges as $\eps\downarrow 0$ for one fixed interior threshold, then it has the same limit for every such threshold. The crossing bound in that theorem holds at a single deterministic radius in $[c_a\xi_a,\xi_a]$; a bound uniform over all larger radii remains open.

(c) For fixed $a\in(0,\Delta_*)$, the existence of a limiting law for $(F_R-\E F_R)/(\eps\sqrt{|E_R|})$ in the crossover regime $\eps\downarrow 0$ with $R/\xi_a\to s\in(0,\infty)$ is also open. For the thermodynamic half-width, the bounds in~\eqref{eq:width} leave a factor of order $1/\eps$ between the lower and upper estimates for $\Delta t_a\xi_a$.
\end{remark}

\section{The exponential rounding scale and bond-density response}\label{sec:scale-proof}

For a finite edge set $D$, its vertex set consists of the endpoints of its edges, and its vertex boundary $\partial_{\mathrm v}D$ consists of those endpoints incident to a lattice edge outside $D$. For a vertex set $D$, we work with its induced graph and write $\partial_{\mathrm e}D$ for the set of lattice edges with exactly one endpoint in $D$. For a set $A$ of medial faces, $\partial_{\mathrm{med}}A$ denotes the set of medial edges separating a face in $A$ from one outside $A$. For a polygon $P$, $\partial P$ denotes its Euclidean boundary. Unless specified otherwise, lattice distances are measured in the maximum norm. We write $\mu_1\preceq\mu_2$ for stochastic domination and $\mu_1\le\mu_2$ for an inequality holding on every measurable event.

Fix the boundary condition and all log activities except $h_e$, and write $\ph$ for the resulting finite-volume measure and $\rho=\ph(X_e)$. For any fixed observable $Y$ of the bond configuration,
\begin{equation}\label{eq:single-edge}
 \partial_{h_e}\ph(Y)
 =\Cov_{\ph}(Y,X_e)
 =\rho(1-\rho)\bigl[\ph(Y\mid X_e=1)-\ph(Y\mid X_e=0)\bigr].
\end{equation}
The first equality follows by differentiating the normalized FK weight, and the conditional means on the right-hand side do not depend on $h_e$. In particular, $\partial_{h_e}\rho=\rho(1-\rho)$, so increasing $h_e$ by $u$ multiplies the odds $\rho/(1-\rho)$ by $e^u$. We also have $\partial_{h_e}\log Z=\rho$, and when $h_e=sU_e$, differentiating with respect to $U_e$ introduces a factor of $s$.

\subsection{Upper bound}\label{sec:adaptive-upper}

Throughout this subsection, the FK measures $\ph_{D,h}^b$ and partition functions $Z_{D,h}^b$ are defined with activities $v_e=v_*e^{h_e}$ for a fixed $v_*>0$. We define $d_D$, $\Delta_R$, and $\xi_a$ with respect to these measures and take $h=\eps U$ in the random environment.

\begin{theorem}\label{thm:upper}
Let $q>1$, $v_*>0$, and $v_e=v_*e^{\eps U_e}$, where the marks $(U_e)$ are i.i.d.\ with a nonconstant real law $\nu$. Then, for all $0<\eps\le 1$ and $a\in(0,1)$,
\begin{equation}\label{eq:upper-bound}
 \log(2+\xi_a) \le C_{q,v_*,\nu}(\eps a)^{-4/3}[\log(2/a)]^{2/3}.
\end{equation}
If $\E e^{|U_e|}<\infty$, the constant $C_{q,v_*,\nu}$ can be chosen uniformly in $v_*$.
\end{theorem}

\begin{proof}
\textbf{Step 1: Boundary free energy and polygon construction.}
For a finite nonempty edge set $D$, we wire the vertices of $\partial_{\mathrm v}D$ together, including those lying on different boundary components, and set
\[
 F_D=\log\!\left(Z_{D,\eps U}^w/Z_{D,\eps U}^f\right),\qquad
 \widehat F_D=F_D-\E F_D,
\]
where the expectation $\E F_D$ is taken for the fixed edge set $D$ under the original product law of the marks. Wiring reduces the component count by at most $|\partial_{\mathrm v}D|-1$, so $(1-|\partial_{\mathrm v}D|)\log q\le F_D\le0$ for every realization. Combining this with single-edge differentiation~\eqref{eq:single-edge} and FK domain monotonicity gives
\begin{equation}\label{eq:basic-b-d}
 \begin{aligned}
 |\widehat F_D|&\le |\partial_{\mathrm v}D|\log q,\qquad
 \partial_{\log v_e}F_D=d_D(e;\eps U),\\
 0&\le d_D(e;\eps U)\le d_{D'}(e;\eps U)\le1\quad(e\in D'\subset D).
 \end{aligned}
\end{equation}

We use the polygon construction of \citet[Section~3.2, Lemmas~3.3--3.8]{DW2023}, in which all lengths and distances are Euclidean. Starting from the closed square $P=[-N,N]^2$, we traverse its sides counterclockwise, beginning with the bottom side. Fix $0<\tau<1/4$. On each side of length $4r$, we propose an outward isosceles triangle of height $\tau r$ whose base is the middle segment of length $2r$. Adding this triangle increases the perimeter by $2r(\sqrt{1+\tau^2}-1)\le\tau^2r$ and replaces the side by four segments; on rejection, the side is divided into four equal segments. The sides of the next generation are ordered by parent, with the four children listed in the direction of traversal.

Each decision uses only the portion of the proposed triangle lying at distance at least $2\tau r/3$ from its base, called the cap. For every sequence of decisions, all polygons remain inside $[-2N,2N]^2$ and the caps are pairwise disjoint. Every accepted cap lies in all subsequent closed polygons, and every rejected cap stays outside both candidate polygons at every later decision.

We run $j=\lfloor\log_{16}N\rfloor-1$ generations. Since each child segment has at least one fourth the length of its parent, $r\ge c\sqrt N$ at every proposal. Each cap has area at least $c\tau r^2$ and perimeter at most $Cr$, and removing a boundary strip of fixed width reduces its area by at most $C(r+1)$. Counting unit cells of the horizontal bond-midpoint lattice therefore gives at least $c'\tau r^2$ horizontal bonds with midpoints in the cap whenever $\tau\sqrt N$ is sufficiently large.

Write $D(P)$ for the set of edges of $\Lambda_{3N}$ whose midpoints lie outside the closed polygonal region $P$. Denote the edge sets before and after a proposed addition by $D$ and $D'$, respectively, and put $G=\widehat F_D-\widehat F_{D'}$, so that $\E G=0$ for fixed polygons. By~\eqref{eq:basic-b-d}, $G$ is increasing in the marks on $D\setminus D'$, decreasing in those on $D'$, and independent of the marks outside $D$. Assume for contradiction that $\Delta_{6N+2}>a$. For every horizontal bond $e$ whose midpoint lies in the cap, the translate of $\Lambda_{6N+2}$ centered at its left endpoint contains $D$, and hence $\E d_D(e;\eps U)\ge\Delta_{6N+2}>a$.

\medskip\noindent\textbf{Step 2: Expected gain on one cap.}
Hold the two polygons fixed, and let $S$ be any nonempty set of horizontal bonds selected by their midpoint positions within the cap. For each bond $e$, draw independent samples $V_e,W_e\sim\nu$ and an independent fair sign $\eta_e$, independently across bonds. Expectations for the construction are taken over these variables together with the independent uniform random variables used in the decisions. Since $\nu$ is nonconstant, there exists a finite $M>0$ such that
\[
 \E\bigl[|V_e-W_e|\one_{\{|V_e|,|W_e|\le M\}}\bigr]>0.
\]
When both $V_e$ and $W_e$ lie in $[-M,M]$, we set $U_e=\max(V_e,W_e)$ if $\eta_e=1$ and $U_e=\min(V_e,W_e)$ if $\eta_e=-1$; otherwise we set $U_e=V_e$. By exchangeability, $U_e$ has law $\nu$, and for fixed $(V_e,W_e)$ it is nondecreasing in $\eta_e$ and changes by at most $2M$ when $\eta_e$ flips.

Fix $e\in S$ and condition on the marks on all other bonds. Write $\rho_b(u)$ for the open marginal at $e$ when $U_e=u$ under boundary condition $b$, and put $d(u)=\rho_w(u)-\rho_f(u)$. By the one-edge FK bounds, the odds at $u=0$ satisfy $r_b\in[v_*/q,v_*]$. Since shifting $U_e$ to $u$ multiplies the odds by $e^{\eps u}$,
\[
 d(u)=(r_w-r_f)\frac{e^{\eps u}}{(1+r_f e^{\eps u})(1+r_w e^{\eps u})},\qquad r_w\ge r_f .
\]
Let $\E_e$ denote expectation over the randomness used to generate $U_e$. Since $r_f\ge v_*/q$, $r_w\le v_*$, and $0<\eps\le 1$, we have
\begin{align*}
 d(u) &\le (r_w-r_f)\frac{1}{r_f} \le \frac{q}{v_*}(r_w-r_f) \qquad (u\in\R),\\*
 d(u) &\ge (r_w-r_f)\frac{e^{-M}}{(1+v_* e^M)^2} \qquad (|u|\le M),
\end{align*}
and therefore $d(u)\ge c_{q,v_*,M}\,\E_e d(U_e)$ for $|u|\le M$.

When $\E e^{|U_e|}<\infty$, this comparison is uniform in $v_*$. Indeed,~\eqref{eq:single-edge} and the chain rule give $d'(u)=\eps(1-\rho_w(u)-\rho_f(u))d(u)$, so $|d'(u)|\le d(u)$ and
\[
 e^{-M}d(0) \le d(u) \quad (|u|\le M),
 \qquad
 \E_e d(U_e) \le d(0)\,\E e^{|U_e|},
\]
so $d(u)\ge c_{M,\nu}\,\E_e d(U_e)$ for $|u|\le M$.

Since $e\in D\setminus D'$, we have $\partial_{U_e}G=\eps d(U_e)$. Integrating between the two samples gives
\begin{align*}
 \E_e[G\eta_e]
 &=\frac{\eps}{2}\E_{V_e,W_e}\!\left[\one_{\{|V_e|,|W_e|\le M\}}
   \int_{\min(V_e,W_e)}^{\max(V_e,W_e)} d(u)\,du\right]\\*
 &\ge \frac{c\eps}{2}\,\E\bigl[|V_e-W_e|\one_{\{|V_e|,|W_e|\le M\}}\bigr]\E_e d(U_e)
 \ge c'\eps\,\E_e d(U_e).
\end{align*}
Setting $Z=|S|^{-1/2}\sum_{e\in S}\eta_e$, averaging over the remaining randomness, and summing over $e\in S$ gives
\[
 \E[GZ]
 = \frac{1}{\sqrt{|S|}}\sum_{e\in S}\E[G\eta_e]
 \ge \frac{c'\eps}{\sqrt{|S|}}\sum_{e\in S}\E d_D(e;\eps U)
 \ge c'\eps a\sqrt{|S|}.
\]

For $T\ge 1$, let $z_T=\max(-T,\min(T,z))$ and set $\pi_T(z)=(1+z_T/T)/2$. At each proposal, we draw a fresh independent uniform random variable on $[0,1]$ and accept the proposal if it is at most $\pi_T(Z)$. Hoeffding's inequality gives $\|Z-Z_T\|_2\le C e^{-cT^2}$. For fixed polygons, $\widetilde G=\E[G\mid(\eta_e)_{e\in S}]$ has mean zero under the product law of the signs and changes by at most $2M\eps$ when a single sign flips. By the Cauchy--Schwarz inequality and the Efron--Stein inequality~\citep{EfronStein1981,Steele1986},
\[
 |\E[G(Z-Z_T)]|
 =|\E[\widetilde G(Z-Z_T)]|
 \le \|\widetilde G\|_2\,\|Z-Z_T\|_2
 \le C M\eps\sqrt{|S|}\,e^{-cT^2}.
\]
Since $\E G=0$, it follows that
\[
 \E[G\pi_T(Z)]
 =\frac{\E[GZ_T]}{2T}
 \ge \frac{\E[GZ]-|\E[G(Z-Z_T)]|}{2T}.
\]
Taking $T=C_0\sqrt{\log(2/a)}$ with $C_0$ sufficiently large yields
\begin{equation}\label{eq:cap-gain}
 \E[G\pi_T(Z)]\ge c_1 g\sqrt{|S|},\qquad
 g=\frac{\eps a}{\sqrt{\log(2/a)}} .
\end{equation}

\medskip\noindent\textbf{Step 3: Conditioning on earlier decisions.}
Condition on a specified list of earlier acceptances and rejections, which fixes the earlier query sets and the present polygons. For each previous query set $S'$, write $Z_{S'}=|S'|^{-1/2}\sum_{e\in S'}\eta_e$. Integrating out the auxiliary uniform variables weights each accepted set by $\pi_T(Z_{S'})$ and each rejected set by $1-\pi_T(Z_{S'})$. Because each weight has mean $1/2$ by sign symmetry, the disjoint caps contribute normalized factors $2\pi_T(Z_{S'})$ and $2(1-\pi_T(Z_{S'}))$, respectively, to the conditional density of the signs, while the mark pairs $(V_e,W_e)$ retain their original law.

Now hold the mark pairs fixed. The queried bonds of every accepted cap lie outside $D$, so their signs do not affect $G\pi_T(Z)$. The queried bonds of every rejected cap belong to $D'$. With all other signs fixed, both $G\pi_T(Z)$ and $1-\pi_T(Z_{S'})$ are decreasing in the signs on a rejected cap $S'$. Harris's inequality for independent signs therefore implies that integrating against the normalized rejection weight can only increase the expectation of $G\pi_T(Z)$. Integrating over each rejected cap in turn and then over the mark pairs shows that~\eqref{eq:cap-gain} remains valid conditional on the earlier decisions. Since rejection leaves $D(P)$ unchanged, this gives a lower bound on the conditional expected increment of $-\widehat F_{D(P)}$.

\medskip\noindent\textbf{Step 4: Summation over generations.}
Let $\ell(P)$ denote the perimeter of $P$. Every vertex of $\partial_{\mathrm v}D(P)$ lies either on the outer square or within distance one of a polygon segment. Since there are at most $C4^j\le C\sqrt N$ segments and $\ell(P)\ge 8N$, counting lattice cells along the segments gives
\[
 |\partial_{\mathrm v}D(P)|\le C(N+\ell(P)+4^j)\le C'\ell(P).
\]
By~\eqref{eq:basic-b-d}, we have $-\widehat F_{D(P)}-A\ell(P)\le 0$ for a sufficiently large constant $A=A(q)$. Because the initial polygon is fixed, this quantity has initial mean $-8AN$.

At every proposal, we query all horizontal bonds with midpoints in the cap. By~\eqref{eq:cap-gain} and the area and perimeter bounds of Step~1, the conditional expected increment of $-\widehat F_{D(P)}-A\ell(P)$ is at least
\[
 c_1 g\sqrt{c'\tau r^2}-A\tau^2 r
 =(c g\sqrt\tau-A\tau^2)r.
\]
Choosing $\tau=c_2 g^{2/3}<1/4$ with $c_2>0$ sufficiently small makes this increment at least $\tau^2r$. In each generation the side lengths $4r$ sum to at least $8N$, so $\sum r\ge 2N$, and summing over all $j$ generations gives
\[
 \E\bigl[-\widehat F_{D(P)}-A\ell(P)\bigr]
 \ge -8AN+2Nj\tau^2.
\]
For $N=\lceil\exp(Kg^{-4/3})\rceil$ with $K$ sufficiently large, $\tau\sqrt N$ satisfies the counting bound of Step~1 and $j\tau^2>4A$. The expected final value is then strictly positive, contradicting $-\widehat F_{D(P)}-A\ell(P)\le 0$. Hence $\Delta_{6N+2}\le a$, proving~\eqref{eq:upper-bound}.
\end{proof}

\subsection{Lower bound and protecting circuits}\label{sec:lower-bound}

Assume the self-dual activities and mark law of Theorem~\ref{thm:rounding}. We first repair a specified FK loop and transform the marks by a signed permutation determined by its enclosed faces. For each fixed loop interior, independence and sign symmetry ensure that this transformation preserves the product law of the marks. Comparing the original and repaired FK probabilities then introduces the ratio of their partition functions.

Extend any free configuration in $\Lambda_R$ to the whole lattice by closing all bonds outside $E_R$. Each vertex of the medial lattice is the midpoint of a primal bond, and the centers of its four incident faces alternate between primal and dual sites. A closed bond pairs adjacent half-edges around the two primal faces, and an open bond pairs them around the two dual faces. Translation by $\mathbf t=(1/2,1/2)$ in primal coordinates interchanges the two pairings. We take $\mathbf t$ as the positive horizontal direction and $(-1/2,1/2)$ as the positive vertical direction in medial coordinates. Away from the box, every loop consists of the four medial edges surrounding a primal site.

Let $n(\omega)$ be the number of loops present only in $\omega$ minus the number present only in the all-closed configuration; both counts are finite. At amplitude $s$, assign to $\omega$ the weight
\[
 (\sqrt q)^{n(\omega)}
 \exp\!\left\{\frac{s}{2}\sum_{e\in E_R}u_e(2\omega_e-1)\right\},
\]
where $\omega_e=X_e(\omega)$. Opening a bond between distinct primal components merges two loops, while opening a bond whose endpoints are already connected creates one loop, so the pure weight ratios are $1/\sqrt q$ and $\sqrt q$, respectively. The sum $\widetilde Z^f_{R,s}(u)$ of these weights satisfies
\[
 \log\widetilde Z^f_{R,s}(u)=\log Z_{\Lambda_R,su}^f-|\Lambda_R|\log q
             -\frac{s}{2}\sum_{e\in E_R}u_e,
\]
and in particular $\partial_{u_e}\log\widetilde Z^f_{R,s}(u)=s\bigl(\ph_{\Lambda_R,su}^f(X_e)-1/2\bigr)$.

Fix an attainable outer medial loop $\gamma$ of a primal cluster, specified by its successive half-edge pairs, so that at any vertex visited twice both turns belong to the data of $\gamma$. Rounding the two turns at each doubly visited vertex into disjoint arcs, and rounding every single turn in the same way, produces a Jordan curve enclosing a set $A$ of medial face centers. Each medial edge of $\gamma$ separates a face in $A$ from one outside $A$, and conversely, since the segment joining neighboring face centers crosses their common edge while avoiding the rounded turns. Thus the length $p$ of $\gamma$ equals $|\partial_{\mathrm{med}} A|$. The face on the inner side of each such edge is primal: successive inner faces along the outer boundary of a primal cluster either coincide at a convex turn or are diagonally opposite at a concave turn. In particular, every dual face in $A$ has all four of its neighbors in $A$.

\begin{lemma}\label{lem:repair}
There exist sets $H_\gamma,I_\gamma\subset E_R$, each of size at most $Cp$, and a signed permutation $T_A$ of the marks with the following properties. The set of configurations containing the specified paired loop $\gamma$ is in bijection with the set of configurations in which all bonds of $H_\gamma$ are closed, and this bijection increases the number of loops by $p/4-1$. The set $I_\gamma$ depends only on the trace of $\gamma$, and
\begin{equation}\label{eq:repair-bound}
\begin{aligned}
 \ph_{\Lambda_R,\eps u}^f(\gamma)
 &\le (\sqrt q)^{1-p/4}
   \exp\!\left\{C\eps\sum_{i\in I_\gamma}|u_i| + \log\widetilde Z^f_{R,\eps}(T_Au) - \log\widetilde Z^f_{R,\eps}(u)\right\}\\
 &\quad \times \ph_{\Lambda_R,\eps T_A u}^f(H_\gamma\text{ closed}).
\end{aligned}
\end{equation}
At $\eps=0$, equality holds in~\eqref{eq:repair-bound}.
\end{lemma}

\begin{proof}
Each medial edge is internal if both incident faces lie in $A$, external if neither does, and lies on $\gamma$ otherwise (see Figure~\ref{fig:repair}). We leave all external loops fixed and translate all internal loops by $\mathbf t$. The translated internal edges avoid the external edges because each original internal edge is incident to a dual face in $A$, whose translate by $\mathbf t$ is a neighboring face that still lies in $A$.

Set $S = \{x\in A : x-\mathbf t\notin A\}$. Every face $x\in S$ is primal; its four boundary edges are neither external nor translated internal edges, and distinct faces of $S$ have disjoint edge sets. In each of the four medial directions, the number of edges leaving $A$ equals $|A_{\mathrm{primal}}| - |A_{\mathrm{dual}}|$, since matching every dual face in $A$ to its preceding primal neighbor in that direction leaves precisely this many unmatched primal faces. Hence $4|S| = p$, so the translation leaves exactly $p$ medial edges unfilled. Inserting an elementary four-step loop around each face of $S$ pairs all half-edges into adjacent pairs, producing valid local turns and a net gain of $|S|-1 = p/4 - 1$ loops.

\begin{figure}[htbp]
 \centering
 \includegraphics[width=0.85\textwidth]{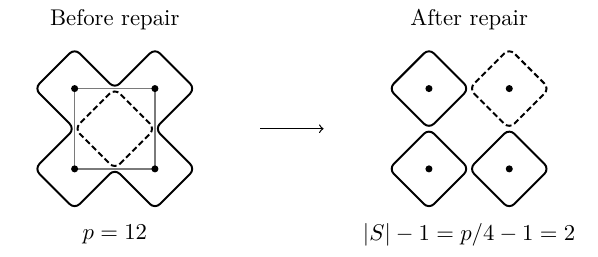}
 \caption{Repair of the cluster formed by the four open sides of a unit square (thin lines), with all other primal bonds closed. The dashed loop shifts by $\mathbf t=(1/2,1/2)$ from the central dual face to the upper-right primal face. Three elementary loops replace the outer loop of length $12$, and all four primal bonds become closed. Exterior loops are omitted.}
 \label{fig:repair}
\end{figure}

At each output vertex, the four incident half-edges belong to the new short loops, the external edges, or the translated internal edges. A vertex with four external edges or four translated internal edges is unrestricted. At every other vertex the local pairing is closed, as the following local checks show.

For a vertex meeting a new short loop, the pairing is closed because the loop surrounds a primal face. Where two external edges meet, the only possible inside face pattern is a single primal face: an inside dual face would require both adjacent primal faces to lie in $A$, so the two external edges turn around the opposite primal face.

Where two translated internal edges meet, inspecting their common source vertex shows that the source edges turn around the dual face opposite the single outside dual face, so after translation they turn around a primal face. At a doubly visited vertex of $\gamma$, the two inside faces are diagonally opposite and no internal or external edges are incident to it.

Let $H_\gamma$ consist of the bonds in $E_R$ whose output pairings are prescribed. Since every prescribed vertex lies on $\gamma$, on $\gamma+\mathbf t$, or at a corner of a face in $S$, we have
\[
 |H_\gamma|\le p+p+4|S|=3p.
\]

Conversely, consider any configuration in which all bonds in $H_\gamma$ are closed. The prescribed pairings form the elementary loops around $S$ and separate the translated internal strands from the external ones. Removing these elementary loops, shifting the internal strands back by $-\mathbf t$, and reinserting $\gamma$ with its prescribed turns gives the inverse configuration. At a doubly visited vertex these turns pair all four half-edges, leaving no choice there, while at every unrestricted vertex the original pairing is either recovered by the inverse translation or left in place.

To verify the inverse for clusters touching the boundary, note that every unrestricted internal source vertex is incident to two dual faces in $A$. Because any dual site outside $[-R+1/2, R-1/2]^2$ admits a dual path to infinity outside the primal box, all enclosed dual face centers lie in $[-R+1/2, R-1/2]^2$. Their translates by $\mathbf t$ are the endpoints of the translated bond, so both endpoints belong to $\Lambda_R$, and the source bond itself also lies in $E_R$ because its two adjacent dual plaquettes are contained in $\Lambda_R$. Finally, unrestricted exterior states remain unchanged, prescribed states outside $E_R$ are closed in the output, and every fixed input state along the prescribed loop takes its attainable value.

Let $M_A$ consist of the bond vertices in $E_R$ whose southwest incident medial face belongs to $A$. We define $T_A$ by cyclically shifting the marks one step to the right and reversing their signs on each maximal row interval of $M_A$, while leaving all other marks unchanged.

At every unrestricted internal source $v$, all four incident faces lie in $A$, so both $v$ and $v+\mathbf t$ belong to $M_A$. Translating the configuration and negating the translated mark preserves its disorder contribution, since translation interchanges the open and closed conventions. Unrestricted external vertices have no incident face in $A$ and are fixed by $T_A$.

The only unmatched contributions arise at input vertices on $\gamma$ and at prescribed output vertices. Including the former together with the inverse-permutation images of the latter in $I_\gamma$, we see that each index appears at most once on each side of the comparison, so the disorder exponent changes by at most $C\eps\sum_{i\in I_\gamma}|u_i|$. Summing over the exact image establishes~\eqref{eq:repair-bound}.
\end{proof}

Next, we control the log partition-function ratio appearing in~\eqref{eq:repair-bound} uniformly over loop interiors. Fix a primal site $x\in\Lambda_R$ and a perimeter scale $P\ge 1$. Let $\mathcal{A}_{x,P}$ denote the collection of face sets $A$ enclosed by attainable outer loops around $x$ with $P\le p_A<2P$, where $p_A=|\partial_{\mathrm{med}}A|$. For fixed $R$ and $s$, set
\[
 L_A=\log\widetilde Z^f_{R,s}(T_AU)-\log\widetilde Z^f_{R,s}(U),\qquad L_\emptyset=0 .
\]

\begin{lemma}\label{lem:pf-fluct}
Suppose that $\nu$ is symmetric and satisfies $\E e^{\kappa|U|} < \infty$ for some $\kappa > 0$. Then for every $\delta > 0$ there exist constants $b, c, \eps_0 > 0$, depending only on $\delta$ and $\nu$ (in particular, uniform in $x$, $P$, and $q$), such that whenever $0 < \eps \le \eps_0$, $0 \le s \le \eps$, and $R \le \exp(b\eps^{-4/3})$,
\begin{equation}\label{eq:pf-fluct}
 \PP\bigl\{\exists A\in\mathcal{A}_{x,P} : |L_A| > \delta p_A\bigr\}
 \le 2\exp\bigl\{-c\min(\eps^{-2}, P/\eps)\bigr\}.
\end{equation}
\end{lemma}

\begin{proof}
All increments vanish at $s=0$. Assume $s>0$, set $\mathcal{A}=\mathcal{A}_{x,P}\cup\{\emptyset\}$, and take $T_\emptyset$ to be the identity. Inserting a site into a row changes the signed images of at most three inputs (namely, the new site and the right endpoints of the adjoining intervals, if present), and the same bound holds for deletion. Since $M_A$ is a translate of $A$ restricted to $E_R$, the signed permutations $T_A$ and $T_B$ differ on at most $3|A\triangle B|$ inputs.

Condition on the marks at all inputs where the two signed images agree. These marks give the same fixed output entries under both transformations. On the remaining positions, sign symmetry implies that each transformation gives independent marks with law $\nu$, so $L_A-L_B$ has conditional mean zero. Each log partition function has coordinate derivatives bounded in absolute value by $s/2$, so their difference is $s$-Lipschitz in each of the remaining marks.

For any $s$-Lipschitz function $h$, set $Y = h(U) - \E h(U)$, so that $|Y| \le s(|U| + \E|U|)$. Using the exponential moment assumption and the elementary inequality $|e^y - 1 - y| \le \frac{1}{2}y^2 e^{|y|}$, we obtain, for $|\theta| \le c_\nu/s$ (with $c_\nu < \kappa/2$),
\begin{align*}
 \E e^{\theta Y}
 &\le 1 + \frac{\theta^2}{2}\,\E\bigl[Y^2 e^{|\theta|\,|Y|}\bigr] \\*
 &\le 1 + \frac{\theta^2 s^2}{2}\,\E\bigl[(|U| + \E|U|)^2 e^{c_\nu(|U| + \E|U|)}\bigr] \\*
 &\le \exp(C_\nu \theta^2 s^2).
\end{align*}
Revealing the remaining marks one at a time produces a martingale whose increments are each conditionally centered $s$-Lipschitz functions of the newly revealed mark. Iterating the moment generating function bound over at most $3|A\triangle B|$ marks, applying Chernoff's inequality, and averaging over the initial conditioning gives, for all $u\ge 1$ and $A\ne B$,
\[
 \PP\bigl\{|L_A - L_B| > C_\nu s\bigl(\sqrt{u|A\triangle B|} + u\bigr)\bigr\} \le 2e^{-u},
\]
and adjusting the constant $C_\nu$ covers $0 < u < 1$ as well.

We apply the mixed-tail chaining bound of \citet[Theorem~3.5]{Dirksen2015} to the process $L_A/(sP)$ with base point $\emptyset$ and the two metrics (up to constant factors)
\[
 d_2(A,B) = \frac{\sqrt{|A\triangle B|}}{P},
 \qquad
 d_1(A,B) = \frac{\one_{\{A\ne B\}}}{P}.
\]
Write $\gamma_1$ and $\gamma_2$ for the chaining functionals in that theorem. Because the bounding rectangle of any loop enclosing $x$ contains $x$ and has each side length at most the loop length, every candidate loop stays within distance $2P+2$ of $x$. Specifying a starting directed edge in this region and recording a left or right turn at each subsequent step gives $\log(2+|\mathcal{A}|) \le CP$. Since $d_1$ is a discrete metric of diameter at most $1/P$,
\[
 \gamma_1(\mathcal{A},d_1)
 \le C\diam_{d_1}(\mathcal{A})\log(2+|\mathcal{A}|)
 \le C.
\]

To control $\gamma_2(\mathcal{A}, d_2)$, let $(g_v)$ be independent standard Gaussian random variables, so that the process $P^{-1}\sum_{v\in A} g_v$ has canonical metric $d_2$. By the Gaussian majorizing-measure theorem~\citep{Talagrand2021} and the bound $p_A < 2P$ for $A\in\mathcal{A}\setminus\{\emptyset\}$,
\[
 \gamma_2(\mathcal{A}, d_2)
 \le C\,\E\sup_{A\in\mathcal{A}\setminus\{\emptyset\}} \frac{1}{P}\Bigl|\sum_{v\in A} g_v\Bigr|
 \le 2C\,\E\sup_{A\in\mathcal{A}\setminus\{\emptyset\}} \frac{1}{p_A}\Bigl|\sum_{v\in A} g_v\Bigr|.
\]
Identify the lattice of medial face centers with a square lattice. For the nearest-neighbor connected components $A_i$ of $A$, every boundary edge of $A$ belongs to exactly one $\partial_{\mathrm{med}}A_i$, so
\[
 \frac{\bigl|\sum_{v\in A} g_v\bigr|}{p_A}
 \le \sum_i \frac{p_{A_i}}{p_A}
              \frac{\bigl|\sum_{v\in A_i} g_v\bigr|}{p_{A_i}}
 \le \max_i \frac{\bigl|\sum_{v\in A_i} g_v\bigr|}{p_{A_i}} .
\]
All such components lie in a box of radius $CR+C$ since exterior primal bonds are closed. The Gaussian lattice-animal estimate of \citet[Proposition~2.2]{DW2023}, obtained from Talagrand's matching estimates, bounds the supremum over simply connected sets in this box, and their equation~(11) extends the absolute-value bound to connected sets with holes. This gives $\gamma_2(\mathcal{A},d_2)\le C[\log(2+R)]^{3/4}$.

Finally, counting rows and columns gives $|A| \le (p_A/4)^2$, so $\diam_{d_2}(\mathcal{A}) \le C$ and $\diam_{d_1}(\mathcal{A}) \le 1/P$. Substituting these estimates into the chaining inequality shows that, for every $u\ge 1$, outside an event of probability at most $2e^{-u}$,
\[
 \sup_{A\in\mathcal{A}}\frac{|L_A|}{P}
 \le C_\nu s\Bigl\{[\log(2+R)]^{3/4} + 1 + \sqrt{u} + \frac{u}{P}\Bigr\}.
\]
Integrating this tail bound gives
\[
 \E\sup_{A\in\mathcal{A}}\frac{|L_A|}{P}
 \le C_\nu s[\log(2+R)]^{3/4},
\]
uniformly in $x$, $P$, and $q$. Since $p_A\ge P$ for nonempty $A$, this also bounds the expected maximal absolute change per unit perimeter.

Choose $b,c>0$ small enough that $C_\nu\bigl((2b)^{3/4}+\sqrt{c}+c\bigr)\le\delta/2$, and set $u = c\min(\eps^{-2}, P/\eps)$. Since $P\ge 1$ and $R\le\exp(b\eps^{-4/3})$, for all sufficiently small $\eps>0$ we have $u\ge c/\eps\ge 1$, $\log(2+R)\le 2b\eps^{-4/3}$, and $C_\nu\eps\le\delta/2$. As $s\le\eps$, $u\le c\eps^{-2}$, and $u/P\le c/\eps$, outside an event of probability at most $2e^{-u}$ we obtain
\begin{align*}
 \sup_{A\in\mathcal{A}_{x,P}}\frac{|L_A|}{p_A}
 \le \sup_{A\in\mathcal{A}}\frac{|L_A|}{P}
 &\le C_\nu s\Bigl\{[\log(2+R)]^{3/4} + 1 + \sqrt{u} + \frac{u}{P}\Bigr\} \\*
 &\le C_\nu\bigl\{(2b)^{3/4} + \eps + \sqrt{c} + c\bigr\}
 \le \delta,
\end{align*}
which proves~\eqref{eq:pf-fluct}.
\end{proof}

We next prove a perimeter estimate for the pure model. Fix $q>4$ and set all bond activities to $\sqrt q$; recall that $\ph_0^f$ and $\ph_0^w$ denote the infinite-volume pure free and wired FK states. Primal connectivity under $\ph_0^f$ and dual connectivity under $\ph_0^w$ decay exponentially with distance~\citep{DGHMT2021}. Since the error in the repair comparison~\eqref{eq:repair-bound} depends on the loop length rather than the diameter, we need an exponential tail bound in terms of the number of medial edges that also covers loops of small diameter and clusters touching the boundary.

\begin{proposition}\label{prop:pure-perimeter}
In any finite free square at the pure critical activity $\sqrt q$, the expected number of outer medial loops of primal clusters enclosing a specified primal site and containing at least $j$ medial edges is at most $C e^{-cj}$. This bound holds uniformly over the square, the site, and $j\ge 1$, and includes clusters that touch the boundary.
\end{proposition}

A long loop visits many blocks and creates both a primal arm and a dual arm in each. We estimate these arm events jointly by coupling the FK measure to the Ashkin--Teller bond model via the six-vertex model. Specifically, we use the FK--six-vertex coupling of \citet{GP2023} (based on the Potts--ice correspondence of \citet{BKW1976}) together with the Ashkin--Teller coupling and bond estimates of \citet{DGO2026}, building on the phase diagram of \citet{ADG2024}.

\begin{proof}
\textbf{Step 1: Coupling in finite volume.}
Set $\sqrt{q} = 2\cosh\lambda$ with $\lambda > 0$, put $c_* = 2\cosh(\lambda/2)$, and define $J$ and $U_{\mathrm{AT}}$ by $\coth(2J) = c_*$ and $e^{-2U_{\mathrm{AT}}} = \sinh(2J)$. Then $0 < J < U_{\mathrm{AT}}$, since $e^{2J}\sinh(2J) = (c_* - 1)^{-1} < 1$. Take an exhaustion of the plane by square primal graphs $D$ of the first kind in \citet[Definition~5.3]{DGO2026}, using the associated height-function domains for the six-vertex spins and the corresponding even-face graphs of \citet[Section~3]{GP2023} for the FK bonds. All edge identifications below concern fixed interior edges as $D$ exhausts the plane.

Let $\Phi_D$ denote the Ashkin--Teller random-cluster law on nested primal bond configurations $\eta\subseteq\zeta$ with exterior bonds $(0,1)$, where a star denotes complementary dual bonds. The finite-volume coupling of \citet[Lemma~5.4]{DGO2026} assigns independent fair signs to the unpinned primal $\zeta$-clusters and dual $\eta^*$-clusters, with both boundary signs fixed to plus; the resulting spins have the six-vertex plus--plus law. Multiplying each spin layer by its own independent fair sign makes the two boundary colors conditionally independent fair signs given $(\eta,\zeta)$, independent of the colors of the unpinned clusters.

For a primal edge $e=ij$ with dual edge $e^*=uv$, write $s_e$ for the product of the spins at $i$ and $u$. Given the spins, we sample the FK bonds independently using the kernel $K_a$ ($a\in\{\lambda,-\lambda\}$): unequal primal spins force $e$ closed, unequal dual spins force $e$ open (nesting prevents both constraints from occurring simultaneously), and when both spin pairs agree, the open-to-closed odds are $e^{a s_e}$ by \citet[Corollary~3.1, (24)]{GP2023}.

Before the global sign flips, $K_a$ gives the boundary-cluster weight $\sqrt q\,e^{-a}$ by \citet[Theorem~7(1)]{GP2023}. Flipping exactly one layer interchanges $K_\lambda$ and $K_{-\lambda}$, so randomizing the global signs and then applying $K_\lambda$ gives an FK law $\overline\ph_D$ whose restriction to interior edges is the equal mixture of the two boundary-weight laws. By \citet[Theorem~6(i)]{GP2023} and \citet[Theorem~5.15]{DGO2026}, respectively, on cylinder functions we have
\[
 \overline{\ph}_D \longrightarrow \overline{\ph} = \frac{1}{2}(\ph_0^f + \ph_0^w),
 \qquad
 \Phi_D \longrightarrow \Phi,
\]
where $\Phi$ is the infinite-volume Ashkin--Teller bond law. We estimate FK arm events under $\overline{\ph}$ using mixing under $\Phi$ and deduce the free-state bound from $\ph_0^f \le 2\overline{\ph}$.

\medskip\noindent\textbf{Step 2: Separated two-arm events.}
Tile the plane by boxes $B_z = Kz + [0,K)^2$ for $z\in\Z^2$ with $K\ge 10$, and let $B_z(t)$ denote the closed $t$-neighborhood of $B_z$. Let $A_z$ be the event that both an open primal arm and an open dual arm connect $B_z(2)$ to the exterior of $B_z(K)$, with each arm stopped on its first exit so that $A_z$ depends only on edges in $B_z(2K)$. Since the primal arm is exponentially unlikely under $\ph_0^f$ and the dual arm is exponentially unlikely under $\ph_0^w$, summing over pairs of endpoints in each pure state gives $\overline{\ph}(A_z) \le CK^4 e^{-cK}$.

In the Ashkin--Teller pair, let $S_z$ be the event that both a primal $\zeta$-circuit and a dual $\eta^*$-circuit enclose $B_z(2K+2)$ and lie between $B_z(3K)$ and $B_z(5K)$. Four overlapping rectangle crossings suffice for each circuit: a failed $\zeta$-crossing forces a $\zeta^*$-crossing between sides at distance at least $cK$, and a failed $\eta^*$-crossing similarly forces an $\eta$-crossing across the same distance. Connectivity in $\eta$ decays exponentially under $\Phi$ by \citet[Theorem~3.5]{DGO2026}, and since the duality in their equation~(9) maps $(\eta,\zeta)$ to $(\zeta^*,\eta^*)$, the same decay holds for $\zeta^*$. Summing over endpoints gives $\Phi(S_z^c) \le CK^4 e^{-cK}$.

On $S_z$, choose one circuit in each layer by a fixed local rule. Every cluster meeting $B_z(2K)$ either hits the selected circuit in its own layer or is trapped inside it. Since a path up to its first hit stays inside the circuit, the bonds in $B_z(5K+2)$ determine which sites connect to the circuit and how the trapped sites partition into clusters.

Given the bonds and the two circuit colors, evaluate the conditional probability of $A_z$ using independent fair colors on the trapped clusters and independent uniform random variables for the FK bonds. Define $f_z$ to be the maximum of these probabilities over the four assignments of the circuit colors on $S_z$, and set $f_z=1$ on $S_z^c$, so that $0\le f_z\le 1$ depends only on the bonds in $B_z(5K+2)$. Write $\Pr(\,\cdot\mid\eta,\zeta)$ for the conditional law in the finite-volume coupling given $(\eta,\zeta)$. Since the four circuit-color assignments are equally likely, on $S_z$ their maximum is at most their sum $4\Pr(A_z\mid\eta,\zeta)$, and hence
\begin{align*}
 \Phi_D(f_z)
 &= \Phi_D(S_z^c) + \Phi_D(f_z\one_{S_z}) \\*
 &\le \Phi_D(S_z^c) + 4\,\Phi_D\bigl(\Pr(A_z\mid\eta,\zeta)\bigr)
 = \Phi_D(S_z^c) + 4\overline{\ph}_D(A_z).
\end{align*}

Suppose now that $\|z_i-z_j\|_\infty\ge 20$ for all $i\ne j$, so that the surrounding buffers are pairwise disjoint. Given $(\eta,\zeta)$, condition on the color of every cluster carrying a selected circuit in a successful buffer (a cluster carrying circuits in several buffers receives a single color). Because the trapped clusters are confined to their respective buffers, their remaining colors and the FK uniform variables are independent across successful buffers, so the conditional probability of the intersection over successful buffers factorizes into a product with each factor at most $f_{z_i}$. Bounding the indicators in the failed buffers by $1$ gives
\[
 \overline{\ph}_D\!\left(\bigcap_i A_{z_i}\right) \le \Phi_D\!\left(\prod_i f_{z_i}\right).
\]
Since the events $A_{z_i}$ and functions $f_{z_i}$ are local for any fixed finite family of separated blocks, both inequalities pass to the limits $\overline{\ph}$ and $\Phi$ as $D$ exhausts the plane.

Apply \citet[Theorem~5.15]{DGO2026} to the two-layer bond law in $B_z(7K)$. Because the inner region $B_z(5K+2)$ contains $O(K^2)$ edges at distance at least $K$ from the exterior of $B_z(7K)$, its marginals under any two exterior boundary conditions differ in total variation by at most $CK^2e^{-cK}$. By the domain Markov property, the conditional expectations of $f_z$ under any two such exteriors differ by at most this error, and averaging one exterior under $\Phi$ gives
\[
 \E_\Phi\bigl[f_z\mid (\eta,\zeta)\text{ outside }B_z(7K)\bigr]
 \le \Phi(f_z)+CK^2e^{-cK}
 \le CK^4e^{-cK}
\]
almost surely, where the second inequality uses our bounds on $\Phi(S_z^c)$ and $\overline{\ph}(A_z)$. Since every other selected function $f_{z_j}$ is measurable outside $B_z(7K)$, repeated conditioning gives
\[
 \overline{\ph}\!\left(\bigcap_{i=1}^m A_{z_i}\right) \le p_K^m,
 \qquad p_K = CK^4 e^{-cK}.
\]

\medskip\noindent\textbf{Step 3: Loop lengths in the plane.}
Along a smoothed medial path, successive incident primal sites either coincide or are joined by an open edge, and the incident dual sites satisfy the analogous property for open dual edges. Whenever a loop of diameter at least $10K$ visits $B_z$, following it from that block until its first exit from $B_z(K+2)$ produces the two arms of $A_z$ along its two sides. Because a loop uses each medial edge at most once, any loop of smaller diameter has at most $C_0K^2$ steps.

Since each block meets at most $C_1K^2$ medial edges, a loop of length $p$ visits an eight-neighbor connected family of $h\ge p/(C_1K^2)$ blocks. Traversing a spanning tree shows that for a fixed root block there are at most $8^{2h}$ such families of size $h$. In each family, at least $h/400$ blocks share the same two coordinate residues modulo $20$, so the probability of observing $A_z$ in all these separated blocks is at most $p_K^{h/400}$. Choosing $K=K(q)$ so that $8^2p_K^{1/400}<1/2$, we find that for $j>C_0K^2$, the $\overline{\ph}$-probability that a fixed medial edge belongs to a loop of length at least $j$ is at most
\[
 \sum_{h\ge j/(C_1K^2)} 8^{2h}p_K^{h/400}\le Ce^{-c'j}.
\]

Let $N_j(x)$ count all full-plane medial loops of length at least $j$ enclosing $x$. Every such loop of length in $[m,2m)$ contains a medial edge within distance $2m+2$ of $x$, and each of the $O((m+1)^2)$ candidate edges belongs to at most one loop. Summing over these candidate edges and over the dyadic length ranges $m=2^r j$ ($r\ge 0$), we obtain, for $j>C_0K^2$,
\[
 \E_{\ph_0^f}[N_j(x)]
 \le 2\,\E_{\overline{\ph}}[N_j(x)]
 \le C\sum_{r\ge 0}(2^r j+1)^2 e^{-c' 2^r j}
 \le C e^{-cj}.
\]
Increasing $C$ extends this bound to all $j\ge 1$.

\medskip\noindent\textbf{Step 4: Loops in a free square.}
Now consider a finite free square $\Lambda$ with all exterior bonds closed. For $j>4$, we first count outer loops enclosing $x$ of length at least $j$ and diameter at most $\alpha j$. Since $x$ lies in the bounding rectangle of every such loop, all visited medial edges and the endpoints of the corresponding primal bonds belong to $T = x + \Lambda_{\lceil \alpha j \rceil + 3}$. Set $B = \Lambda \cap T$, and let $Y$ count the same small-diameter outer loops after all bonds outside $E(B)$ are closed. Every previously counted loop survives this restriction because its prescribed turns are preserved, with incident primal sites remaining joined along the inside and dual sites along the outside.

Under the pure free measure $\ph_{\Lambda,0}^f$, conditioning on the bonds outside $E(B)$ induces a boundary partition on $B$ that reduces the number of open clusters of an interior configuration $\omega$ by $m(\omega)$, where $0\le m(\omega)\le|\partial_{\mathrm v}B|$. The density of this conditional law relative to $\ph_{B,0}^f$ is therefore
\[
 \frac{q^{-m(\omega)}}{\E_{\ph_{B,0}^f}[q^{-m}]}\le q^{|\partial_{\mathrm v}B|}.
\]

Under $\ph_0^f$, the edge cut $\partial_{\mathrm e}B$ is closed with probability at least $(1+\sqrt q)^{-|\partial_{\mathrm e}B|}$ by finite energy. Conditional on this event, the interior law is $\ph_{B,0}^f$, and every loop counted by $Y$ also occurs in the full plane. Indeed, $j>4$ rules out loops around isolated exterior sites, and every primal bond visited by a counted loop has an endpoint on its cluster in $B$, so its state is determined either in $E(B)$ or on the closed cut. Hence $\E_{\ph_0^f}[N_j(x)]\ge\ph_0^f(\partial_{\mathrm e}B\text{ closed})\,\E_{\ph_{B,0}^f}[Y]$. Because $B$ is a rectangle with $|\partial_{\mathrm e}B|+|\partial_{\mathrm v}B|\le C(\alpha j+1)$, the expected small-diameter count in $\Lambda$ is at most
\begin{align*}
 q^{|\partial_{\mathrm v} B|}\,\E_{\ph_{B,0}^f}[Y]
 &\le q^{|\partial_{\mathrm v} B|}\,\frac{\E_{\ph_0^f}[N_j(x)]}{\ph_0^f(\partial_{\mathrm e}B\text{ closed})} \\*
 &\le q^{|\partial_{\mathrm v} B|}(1+\sqrt q)^{|\partial_{\mathrm e}B|}\,\E_{\ph_0^f}[N_j(x)]
 \le e^{C_q(\alpha j + 1)}\,\E_{\ph_0^f}[N_j(x)].
\end{align*}
Choose $\alpha>0$ so that $C_q\alpha$ is smaller than the decay rate in the planar bound on $\E_{\ph_0^f}[N_j(x)]$; this gives the required estimate for loops of diameter at most $\alpha j$.

For the remaining loops, any enclosing outer loop of diameter in $[t,2t)$ has two incident primal sites in its cluster at distance at least $t-2$, both within distance $2t+2$ of $x$. Finite-volume free connectivity probabilities are bounded above by those under $\ph_0^f$. Summing over pairs of sites bounds the probability that such a loop occurs by $C(t+1)^4e^{-ct}$, while edge disjointness bounds the number of such loops by $C(t+1)^2$. Summing over $t=2^k\alpha j$ ($k\ge 0$) gives an expected count of at most
\[
 \sum_{k\ge 0} C(2^k\alpha j+1)^6 e^{-c 2^k\alpha j} \le C e^{-c' j},
\]
and increasing the constant for small $j$ completes the proof.
\end{proof}

The next two lemmas control the probability of the closed-bond event produced by the repair. Combined with Lemma~\ref{lem:pf-fluct}, they give protecting circuits.

\begin{lemma}\label{lem:avg-comparison}
Fix a finite graph and a boundary partition, and write $\mu_{\boldsymbol v}$ for the FK measure with cluster weight $q\ge 1$ and positive activities $\boldsymbol v=(v_e)_e$. Let $(Y_e)_e$ be independent positive random variables satisfying $\E Y_e+\E Y_e^{-1}<\infty$ for every $e$. Then
\[
 \mu_{(v_e/\E Y_e^{-1})_e}
 \preceq \E\mu_{(v_e Y_e)_e}
 \preceq \mu_{(v_e\E Y_e)_e}.
\]
\end{lemma}

\begin{proof}
Fix the activities on all edges other than $e$, and let $x$ be the open marginal of $e$ at activity $v_e$. Multiplying $v_e$ by $y>0$ multiplies the normalized FK density by $y^{X_e}/(1+x(y-1))$, so averaging over $Y=Y_e$ produces the same measure as replacing $Y_e$ by the deterministic multiplier
\[
 D(x)=\frac{\E[Y/(1+x(Y-1))]}{\E[1/(1+x(Y-1))]}.
\]
For $x'>x$, the ratio $(1+x(y-1))/(1+x'(y-1))$ is decreasing in $y$, so $D(x')\le D(x)$. Its endpoint values are $D(0)=\E Y$ and $D(1)=(\E Y^{-1})^{-1}$. For any increasing test function, FK monotonicity bounds its expectation above and below using these two endpoint multipliers. Since the endpoints are deterministic, we may integrate over the remaining independent multipliers and iterate edge by edge.
\end{proof}

\begin{lemma}\label{lem:closed-edge-tilt}
On a finite free square with $q>4$, let $\mu_\tau$ denote the homogeneous FK measure at activity $\sqrt q\,e^\tau$. Then there exists a constant $C_q>0$ such that for every set of bonds $H$ and every log-activity displacement field $h$ with $\|h\|_\infty\le\ell\le 1$,
\begin{equation}\label{eq:closed-edge-tilt}
 \ph_h^f(H\text{ closed}) \le e^{C_q\ell|H|}\mu_0(H\text{ closed}).
\end{equation}
\end{lemma}

\begin{proof}
Since the event $\{H\text{ closed}\}$ is decreasing, it suffices to compare $\mu_{-\ell}$ with $\mu_0$. For $-\ell\le\tau\le 0$,
\[
 -\frac{d}{d\tau}\log\mu_\tau(H\text{ closed})
 =\sum_e\bigl[\mu_\tau(X_e)-\mu_\tau(X_e\mid H\text{ closed})\bigr],
\]
where the sum runs over all bonds of the square. We couple $\mu_\tau$ above $\mu_\tau(\,\cdot\mid H\text{ closed})$ by exploring the open clusters in the upper configuration that meet an endpoint of $H$. Each edge incident to these clusters is inspected in both configurations using ordered conditional probabilities and a common uniform random variable, with all bonds of $H$ kept closed in the lower configuration. Once the exploration terminates, all edges leaving the explored clusters are closed in both configurations, so the remaining free laws coincide and may be coupled identically. Let $V(H)$ be the set of endpoints of bonds in $H$, and write $\mathcal C_v$ for the open cluster of $v$ in the upper configuration. Every edge on which the two configurations disagree is incident to $\bigcup_{v\in V(H)}\mathcal C_v$, and each vertex has degree at most $4$. Using $|V(H)|\le 2|H|$ together with monotonicity in $\tau\le 0$ and free domain monotonicity, we obtain
\begin{align*}
 -\frac{d}{d\tau}\log\mu_\tau(H\text{ closed})
 &\le 4\sum_{v\in V(H)}\E_{\mu_\tau}[|\mathcal C_v|] \\*
 &\le 8|H|\sum_{y\in\Z^2}\ph_0^f(0\leftrightarrow y)
 = C_q|H|,
\end{align*}
where $C_q<\infty$ by exponential decay under $\ph_0^f$. Integrating from $-\ell$ to $0$ gives
\[
 \log\frac{\mu_{-\ell}(H\text{ closed})}{\mu_0(H\text{ closed})}
 \le C_q\ell|H|,
\]
which yields~\eqref{eq:closed-edge-tilt}.
\end{proof}

For $1\le k\le R$, set $m=\lfloor k/5\rfloor$ and $n=\lfloor 2k/5\rfloor$. On either the primal or the dual embedded lattice, a protecting circuit is a simple open circuit whose edges lie entirely in the planar shell $\{z\in\R^2:m\le\|z\|_\infty\le n\}$ and whose bounded complementary component contains the origin (and hence, whenever $m>0$, the entire open square $(-m,m)^2$). Let $B_k^f$ denote the event that no dual-open protecting circuit exists, and let $B_k^w$ denote the event that no primal-open protecting circuit exists.

\begin{proposition}\label{prop:protecting-circuits}
There exist constants $b_0, c, C > 0$ such that for all sufficiently small $\eps > 0$, all $1\le k\le R \le \exp(b_0\eps^{-4/3})$, all $0\le s\le \eps$, and both $b\in\{f,w\}$,
\begin{equation}\label{eq:protecting-circuits}
 \E\ph_{\Lambda_R, sU}^b(B_k^b) \le C e^{-ck} + C e^{-c/\eps^2}.
\end{equation}
\end{proposition}

\begin{proof}
Consider first the free square. When $s=0$, Proposition~\ref{prop:pure-perimeter} bounds the expected number of enclosing loops directly, and the wired case follows from the duality reduction at the end of the proof. Assume now that $0<s\le\eps$. Fix an attainable outer loop $\gamma$ of length $p$, with enclosed face set $A$ and repaired bond set $H = H_\gamma$, and write $D_\gamma = \{H\text{ closed}\}$. By Lemma~\ref{lem:repair}, the unmatched disorder contribution is bounded by $Y_\gamma = Cs\sum_{i\in I_\gamma}|U_i|$, where the index set $I_\gamma$ has cardinality at most $Cp$ and depends only on the trace of $\gamma$.

For any fixed $r\ge 1$, take $\eps$ small enough that $rCs\le\kappa$. By convexity, $\log\E e^{t|U|}\le(t/\kappa)\log\E e^{\kappa|U|}$ for $0\le t\le\kappa$, so independence and $|I_\gamma|\le Cp$ give
\begin{align*}
 \bigl(\E e^{rY_\gamma}\bigr)^{1/r}
 &= \bigl(\E e^{rCs|U|}\bigr)^{|I_\gamma|/r} \\*
 &\le \exp\!\left\{\frac{Cs|I_\gamma|}{\kappa}\log\E e^{\kappa|U|}\right\}
 \le e^{C_\nu sp}.
\end{align*}

Because the signed permutation $T_A$ preserves the product law of the marks, Lemmas~\ref{lem:avg-comparison} and~\ref{lem:closed-edge-tilt} give
\[
 \E\ph_{\Lambda_R, sT_A U}^f(D_\gamma)
 \le \mu_{-\ell_s}(D_\gamma)
 \le e^{C_q \ell_s |H|}\mu_0(D_\gamma),
 \qquad \ell_s = \log\E e^{-sU} \le C_\nu s^2,
\]
where the bound on $\ell_s$ follows from centering and the exponential moment of $U$. The single-edge conditional closing bound gives $\mu_0(D_\gamma)\ge(1+\sqrt q)^{-|H|}$.

Let $\alpha>1$, set $r=\alpha/(\alpha-1)$, and let $G$ be any event depending on the marks on which $L_A\le\delta p$. Applying Lemma~\ref{lem:repair} and H\"older's inequality gives
\begin{equation}\label{eq:loop-good-event}
\begin{aligned}
 \E\bigl[\one_G\,\ph_{\Lambda_R, sU}^f(\gamma)\bigr]
 &\le (\sqrt q)^{1-p/4} e^{\delta p}
      \bigl(\E e^{rY_\gamma}\bigr)^{1/r}
      \bigl(\E\ph_{\Lambda_R, sT_A U}^f(D_\gamma)\bigr)^{1/\alpha} \\
 &\le (\sqrt q)^{1-p/4}
      \exp\bigl\{(\delta + C_\nu s + C_{q,\nu} s^2)p\bigr\}\,\mu_0(D_\gamma)^{1/\alpha} \\
 &\le \exp\Bigl\{\bigl[\delta + C_\nu s + C_{q,\nu} s^2 + C_q(1 - 1/\alpha)\bigr]p\Bigr\}\mu_0(\gamma),
\end{aligned}
\end{equation}
where we used $|H|\le Cp$, $\ph^f_{\Lambda_R,sT_AU}(D_\gamma)\le 1$, and the pure identity $\mu_0(\gamma)=(\sqrt q)^{1-p/4}\mu_0(D_\gamma)$. Letting $c_{\mathrm{p}}$ denote the decay rate in Proposition~\ref{prop:pure-perimeter}, we choose $\delta>0$ small, then $\alpha>1$ close to $1$, and finally $\eps>0$ small enough that the coefficient of $p$ in the final exponential is at most $c_{\mathrm{p}}/4$.

At fixed $R$ and $s$, take $x\in\Lambda_R$ and $P\ge 1$, and let $\Gamma$ denote the set of attainable outer loops enclosing $x$ with $P\le p<2P$. For $R\le\exp(b_0\eps^{-4/3})$ with $b_0$ sufficiently small, Lemma~\ref{lem:pf-fluct} provides a common event $G$ on which $L_A\le\delta p$ for every $\gamma\in\Gamma$, with $\PP(G^c)\le 2\exp\{-c\min(\eps^{-2},P/\eps)\}$. Splitting according to $G$ and applying~\eqref{eq:loop-good-event} together with Proposition~\ref{prop:pure-perimeter} gives
\begin{align*}
 \E\ph^f_{\Lambda_R,sU}\!\left(\bigcup_{\gamma\in\Gamma}\{\gamma\text{ occurs}\}\right)
 &\le \PP(G^c)+\sum_{\gamma\in\Gamma}\E\!\left[\one_G\ph^f_{\Lambda_R,sU}(\gamma)\right]\\*
 &\le \PP(G^c)+e^{c_{\mathrm{p}}P/2}\sum_{\gamma\in\Gamma}\mu_0(\gamma)\\*
 &\le 2\exp\bigl\{-c\min(\eps^{-2},P/\eps)\bigr\}+C e^{-c_{\mathrm{p}}P/2}.
\end{align*}
Because each outer loop uses at most $C(R+1)^2$ medial edges, there are at most $C\log(2+R)$ nonempty dyadic ranges $P=2^u j$ ($u\ge 0$). Summing over these ranges and using $e^{-\min(a,b)}\le e^{-a}+e^{-b}$ bounds the disorder-averaged probability that an outer loop of length at least $j$ encloses $x$ by
\[
 \sum_{P=2^u j\le C(R+1)^2}
 \Bigl(2e^{-c/\eps^2}+2e^{-cP/\eps}+C e^{-c_{\mathrm{p}}P/2}\Bigr)
 \le C e^{-cj} + C\log(2+R)\,e^{-c/\eps^2}.
\]

For large $k$, explore all primal sites reachable by open paths from $I_k=\{x\in\Z^2:\|x\|_\infty\le m+2\}$. If none of these paths reaches a vertex of norm at least $n-2$, then the duals of the edges leaving the explored set contain a dual-open protecting circuit surrounding $(-m,m)^2$. Thus $B_k^f$ forces an open path from some $x\in I_k$ to distance at least $n-m-4\ge c_1 k$, so the outer loop of its cluster has length at least $j_k=\lceil c_2 k\rceil$ and encloses $x$. Applying a union bound over $x\in I_k$ (with $|I_k|\le Ck^2$) and using $k\le R\le\exp(b_0\eps^{-4/3})$ gives, for all sufficiently small $\eps>0$,
\begin{align*}
 \E\ph_{\Lambda_R,sU}^f(B_k^f)
 &\le \sum_{x\in I_k}\bigl(Ce^{-cj_k} + C\log(2+R)\,e^{-c/\eps^2}\bigr) \\*
 &\le C'k^2 e^{-cc_2 k} + C'k^2\log(2+R)\,e^{-c/\eps^2} \\*
 &\le C''e^{-c_3 k} + C''e^{-c/(2\eps^2)},
\end{align*}
since $k^2\log(2+R)\le C\eps^{-4/3}\exp(2b_0\eps^{-4/3})$. This proves~\eqref{eq:protecting-circuits} for $b=f$.

Under wired boundary conditions, the perimeter bonds have identified endpoints and factor out of the measure, while the complementary dual bonds on the $2R\times 2R$ square of interior face centers have free boundary conditions and log-activity displacements $-sU_e$. Applying the same exploration on the dual lattice shows that $B_k^w$ forces a dual-open path from a dual site of norm at most $m+2$ to one of norm at least $n-2$. Translating by $(1/2,1/2)$ maps this dual square onto $[1-R,R]^2\cap\Z^2\subset\Lambda_R$ while preserving the endpoint separation. Because the path event is increasing, free domain monotonicity bounds its probability by that in $\Lambda_R$ with the translated marks extended independently to the larger box. By sign symmetry, these marks have the original product law. Applying the free-square loop estimate to each of the $O(k^2)$ possible inner endpoints gives~\eqref{eq:protecting-circuits} for $b=w$. Increasing $C$ covers bounded $k$ in both cases.
\end{proof}

To deduce the lower bound in Theorem~\ref{thm:rounding} from Proposition~\ref{prop:protecting-circuits}, we record the following local comparison.

\begin{lemma}\label{lem:local-comparison}
Fix $1\le k\le R$ and set $m=\lfloor k/5\rfloor$. For fixed marks and $s\ge 0$, write $\mu_R^b=\ph_{\Lambda_R,sU}^b$ and $\mu_k^b=\ph_{\Lambda_k,sU}^b$ for $b\in\{f,w\}$. Then, for every increasing event $F$ depending only on bonds strictly inside $(-m,m)^2$,
\begin{equation}\label{eq:local-circuit-comparison}
 |\mu_R^b(F)-\mu_k^b(F)|\le\mu_R^b(B_k^b).
\end{equation}
Moreover, if a bond $e\in E_R\setminus E_k$ is conditioned to take a prescribed state $\eta\in\{0,1\}$, then
\[
\begin{aligned}
 \mu_R^f(F\mid X_e=\eta)-\mu_k^f(F)&\le\mu_R^f(B_k^f\mid X_e=\eta),\\
 \mu_k^w(F)-\mu_R^w(F\mid X_e=\eta)&\le\mu_R^w(B_k^w\mid X_e=\eta).
\end{aligned}
\]
Finally, let $b_0>0$ be as in Proposition~\ref{prop:protecting-circuits}, and let $F$ be an increasing event on a fixed finite set of bonds. Along every sequence with $R\to\infty$, $\eps\downarrow 0$, $s\in[0,\eps]$, and $R\le\exp(b_0\eps^{-4/3})$, we have, for both boundary conditions $b\in\{f,w\}$,
\begin{equation}\label{eq:local-pure-limit}
 \E\bigl|\ph_{\Lambda_R,sU}^b(F)-\ph_0^b(F)\bigr|\longrightarrow 0 .
\end{equation}
\end{lemma}

\begin{proof}
Domain monotonicity gives $\mu_R^f(F)\ge\mu_k^f(F)$ and $\mu_R^w(F)\le\mu_k^w(F)$. On $(B_k^b)^c$, we expose the outermost protecting circuit from the outside: disjoint protecting circuits are nested, and the outer boundary of the union of two intersecting protecting circuits contains a circuit enclosing both, so the outermost circuit is determined by its bonds and the configuration outside it. By the domain Markov property, a dual-open circuit induces free boundary conditions in its interior, and a primal-open circuit induces wired boundary conditions there. Because this interior is contained in $\Lambda_k$, the conditional probability of $F$ is at most $\mu_k^f(F)$ in the free case and at least $\mu_k^w(F)$ in the wired case. This gives~\eqref{eq:local-circuit-comparison}. Conditioning on $\{X_e=\eta\}$ for a bond $e\in E_R\setminus E_k$, the same exploration gives the one-sided comparison with the failure probability conditioned on $\{X_e=\eta\}$.

To prove~\eqref{eq:local-pure-limit}, choose $k$ large enough that the bonds supporting $F$ lie in $(-m,m)^2$. By the triangle inequality,~\eqref{eq:local-circuit-comparison}, and Proposition~\ref{prop:protecting-circuits},
\begin{align*}
 \E\bigl|\ph_{\Lambda_R,sU}^b(F)-\ph_0^b(F)\bigr|
 &\le \E\bigl|\mu_R^b(F)-\mu_k^b(F)\bigr|
      + \E\bigl|\mu_k^b(F)-\ph_{\Lambda_k,0}^b(F)\bigr|
      + \bigl|\ph_{\Lambda_k,0}^b(F)-\ph_0^b(F)\bigr| \\*
 &\le Ce^{-ck}+Ce^{-c/\eps^2}
      + \E\bigl|\mu_k^b(F)-\ph_{\Lambda_k,0}^b(F)\bigr|
      + \bigl|\ph_{\Lambda_k,0}^b(F)-\ph_0^b(F)\bigr|.
\end{align*}
At fixed $k$, finite-volume continuity and bounded convergence show that the second-to-last term tends to zero as $\eps\downarrow 0$. Letting $R\to\infty$, $\eps\downarrow 0$, and then $k\to\infty$ proves~\eqref{eq:local-pure-limit}.
\end{proof}

\begin{proof}[Proof of Theorem~\ref{thm:rounding}]
Set $R_\eps=\lfloor\exp(b_0\eps^{-4/3})\rfloor$. Applying~\eqref{eq:local-pure-limit} to $F=\{X_{e_0}=1\}$ with $s=\eps$ gives $\Delta_{R_\eps}(\eps)\to\Delta_*$ as $\eps\downarrow 0$. For any fixed $a\in(0,\Delta_*)$, we therefore have $\Delta_{R_\eps}(\eps)>a$ for all sufficiently small $\eps>0$, and since $\Delta_R(\eps)$ is nonincreasing in $R$, it follows that $\xi_a(\eps)>R_\eps$. This proves the lower bound in~\eqref{eq:scale}, and Theorem~\ref{thm:upper} gives the upper bound.
\end{proof}

\subsection{Second-order bond-density response}\label{sec:local-energy}

For fixed marks, write
\[
 \rho_{R,s}^b(e) = \ph_{\Lambda_R,sU}^b(X_e),
 \qquad
 C_{R,s}^b(e,e') = \Cov_{\ph_{\Lambda_R,sU}^b}(X_e,X_{e'}),
\]
and let $\operatorname{dist}(e,e')=\|\midp(e)-\midp(e')\|_\infty$ denote the distance between the midpoints of $e$ and $e'$.

\begin{theorem}\label{thm:local-energy}
Let $b_0>0$ be as in Proposition~\ref{prop:protecting-circuits}. For all sufficiently small $\eps>0$, all $1\le R\le \exp(b_0\eps^{-4/3})$, all $0\le s\le \eps$, every $e\in E_R$, and both boundary conditions $b\in\{f,w\}$,
\[
 0 \le \E C_{R,s}^b(e_0,e) \le C e^{-c\operatorname{dist}(e,e_0)} + C e^{-c/\eps^2},
 \qquad
 \bigl|\E \rho_{R,\eps}^b(e_0) - \rho_{R,0}^b(e_0)\bigr| \le C\eps^2.
\]
Moreover, for each fixed $d_0>0$ there exists $c' = c'(d_0) > 0$ such that the first bound improves to $C e^{-c'\operatorname{dist}(e,e_0)}$ whenever $R\le d_0\eps^{-2}$.
\end{theorem}

\begin{proof}
For a bond $e\in E_R$ sufficiently far from $e_0$, set $k=\lfloor\operatorname{dist}(e,e_0)/4\rfloor$ and $F=\{X_{e_0}=1\}$. Write $\mu_R^b=\ph_{\Lambda_R,sU}^b$, and for either law $\mu=\mu_R^b$ put $p=\mu(X_e=1)$. The covariance admits the two representations
\[
\begin{aligned}
 \Cov_\mu(\one_F,X_e)
 &=p\,[\mu(F\mid X_e=1)-\mu(F)]\\
 &=(1-p)\,[\mu(F)-\mu(F\mid X_e=0)].
\end{aligned}
\]
Because $e$ lies outside $\Lambda_k$, Lemma~\ref{lem:local-comparison} and domain monotonicity give
\[
\begin{aligned}
 \mu_R^f(F\mid X_e=1)-\mu_R^f(F)&\le \mu_R^f(B_k^f\mid X_e=1),\\
 \mu_R^w(F)-\mu_R^w(F\mid X_e=0)&\le \mu_R^w(B_k^w\mid X_e=0).
\end{aligned}
\]
Multiplying by the corresponding conditioning probabilities and using positive association gives
\[
\begin{aligned}
 0\le C_{R,s}^f(e_0,e)
 &\le\mu_R^f(B_k^f,X_e=1)\le\mu_R^f(B_k^f),\\
 0\le C_{R,s}^w(e_0,e)
 &\le\mu_R^w(B_k^w,X_e=0)\le\mu_R^w(B_k^w).
\end{aligned}
\]
Averaging over the marks and applying Proposition~\ref{prop:protecting-circuits} proves the covariance bound, with bounded distances covered by increasing $C$. When $R\le d_0\eps^{-2}$, we have $\operatorname{dist}(e,e_0)\le R+1$, so the exceptional term $Ce^{-c/\eps^2}$ is also at most $Ce^{-c'\operatorname{dist}(e,e_0)}$.

Fix $b$, $R$, and $s$, and replace the displacement at a single bond $e$ by $z$ while keeping the displacement at every other bond $e'$ equal to $sU_{e'}$. Write $\rho_e(z)$ for the open marginal at $e$, $C_e(z)$ for its covariance with $X_{e_0}$, and $\delta_e$ for the difference between the conditional expectations of $X_{e_0}$ given $X_e=1$ and $X_e=0$; then $\delta_e\ge 0$ is independent of $z$, even when $e=e_0$. By~\eqref{eq:single-edge},
\begin{align*}
 C_e(z) &= \rho_e(z)\bigl(1-\rho_e(z)\bigr)\delta_e,
 \qquad \rho_e'(z) = \rho_e(z)\bigl(1-\rho_e(z)\bigr), \\*
 C_e'(z) &= \bigl(1-2\rho_e(z)\bigr)\rho_e'(z)\delta_e
 = \bigl(1-2\rho_e(z)\bigr)C_e(z).
\end{align*}
Since $|1-2\rho_e(z)|\le 1$ and $C_e(z)\ge 0$, it follows that
\[
 e^{-|z-z'|}C_e(z')\le C_e(z)\le e^{|z-z'|}C_e(z').
\]

Differentiating the finite-volume marginal at amplitude $s$ gives $\partial_s \rho_{R,s}^b(e_0) = \sum_{e\in E_R}U_e C_e(sU_e)$, and dominated convergence justifies differentiating under $\E$ because $\sum_{e\in E_R}|U_e|$ is integrable. Since the marks are centered and $C_e(0)$ is independent of $U_e$, we have $\E[U_eC_e(0)]=0$, and integrating $C_e'=(1-2\rho_e)C_e$ gives
\begin{equation}\label{eq:deriv-T}
\begin{aligned}
 \frac{d}{ds}\E \rho_{R,s}^b(e_0)
 &= \sum_{e\in E_R}\E\bigl[U_e\bigl(C_e(sU_e)-C_e(0)\bigr)\bigr] \\
 &= s\sum_{e\in E_R} \E\!\left[U_e^2 \int_0^1 \bigl(1 - 2\rho_e(\theta s U_e)\bigr) C_e(\theta s U_e)\,d\theta\right]
 = s T_R^b(s),
\end{aligned}
\end{equation}
where $T_R^b(s)$ denotes the sum on the right-hand side.

Set $s_0 = \min(1, \kappa/2)$ and assume $\eps \le s_0$. Conditional on all marks other than $U_e$, we have $C_e(\theta s U_e) \le e^{s_0|U_e|} C_e(0)$ and $C_e(s U_e) \ge e^{-s_0|U_e|} C_e(0)$. Writing $\E_e$ for expectation over $U_e$ alone and using $|1-2\rho_e|\le 1$, we obtain
\begin{align*}
 \left|\E_e\!\left[U_e^2 \int_0^1 \bigl(1 - 2\rho_e(\theta s U_e)\bigr) C_e(\theta s U_e)\,d\theta\right]\right|
 &\le C_e(0)\,\E\bigl[U^2 e^{s_0|U|}\bigr] \\*
 &\le \frac{\E\bigl[U^2 e^{s_0|U|}\bigr]}{\E e^{-s_0|U|}}\,\E_e\bigl[C_e(sU_e)\bigr]
 = K\,\E_e\bigl[C_{R,s}^b(e_0,e)\bigr],
\end{align*}
where $K = \E[U^2 e^{s_0|U|}]/\E e^{-s_0|U|} < \infty$. Averaging over the remaining marks and applying the covariance bound gives, for $0\le s\le \eps$,
\[
 |T_R^b(s)|
 \le K\sum_{e\in E_R}\E C_{R,s}^b(e_0,e)
 \le C+CR^2e^{-c/\eps^2}\le C,
\]
where the final bound is uniform for $R\le\exp(b_0\eps^{-4/3})$ because $R^2e^{-c/\eps^2}\le\exp(2b_0\eps^{-4/3}-c/\eps^2)\to 0$. Integrating~\eqref{eq:deriv-T} from $0$ to $\eps$ then gives
\[
 \bigl|\E \rho_{R,\eps}^b(e_0) - \rho_{R,0}^b(e_0)\bigr|
 = \left|\int_0^\eps s T_R^b(s)\,ds\right|
 \le C\eps^2. \qedhere
\]
\end{proof}

We now deduce Theorem~\ref{thm:energy-expansion} from Theorem~\ref{thm:local-energy} and~\eqref{eq:local-pure-limit}.

\begin{proof}[Proof of Theorem~\ref{thm:energy-expansion}]
Consider any sequence with $R\to\infty$, $\eps\downarrow 0$, and $R\le\exp(b_0\eps^{-4/3})$, and set $s=u\eps$ for $u\in[0,1]$ in~\eqref{eq:deriv-T}.

Fix an edge $e\in E(\Z^2)$. Changing its displacement from $sU_e$ to $\theta sU_e$ alters the probability of any one- or two-edge event by at most $s|U_e|$, since the derivative is a covariance of two indicators. By~\eqref{eq:local-pure-limit}, the one-edge marginals and the joint open probability therefore converge in $L^1$ to their pure values, uniformly in $\theta\in[0,1]$. Because the factors multiplying $U_e^2$ in~\eqref{eq:deriv-T} are bounded, truncating $U_e^2$ and using $\E U_e^2=\sigma^2$ shows that the summand corresponding to $e$ converges to
\[
 \sigma^2(1 - 2\rho_b)\Cov_{\ph_0^b}(X_{e_0}, X_e),
 \qquad \rho_b = \ph_0^b(X_e).
\]
For any fixed $d>0$, the sum of the absolute values of the terms with $\operatorname{dist}(e,e_0)>d$ is at most
\[
 C\sum_{\operatorname{dist}(e,e_0)>d} e^{-c\operatorname{dist}(e,e_0)}+CR^2e^{-c/\eps^2},
\]
where the second term tends to zero in the stated window and the first tends to zero as $d\to\infty$.

Under planar duality, $X_e$ is replaced by $1-X_{e^*}$, so $\rho_w=1-\rho_f$ and the two infinite covariance sums coincide via a lattice isometry. Their common value $\chi_q^{\mathrm{bond}}$ is finite by the spatial decay estimate and positive since every summand is nonnegative and $\Var_{\ph_0^f}(X_{e_0})>0$.

It follows that for every $u\in[0,1]$,
\[
 T_R^w(u\eps)-T_R^f(u\eps)
 \longrightarrow \sigma^2\bigl[(1-2\rho_w)-(1-2\rho_f)\bigr]\chi_q^{\mathrm{bond}}
 = -2\sigma^2\Delta_*\,\chi_q^{\mathrm{bond}}.
\]
By~\eqref{eq:deriv-T}, the uniform bound on $T_R^b$, and dominated convergence,
\[
 \frac{\Delta_R(\eps)-\Delta_R(0)}{\eps^2}
 = \int_0^1 u\bigl[T_R^w(u\eps)-T_R^f(u\eps)\bigr]\,du
 \longrightarrow -\sigma^2\Delta_*\,\chi_q^{\mathrm{bond}}.
\]
Since $\Delta_R(0)\to\Delta_*$ as $R\to\infty$, we also obtain $\Delta_R(\eps)\to\Delta_*$.
\end{proof}

\section{Comparing the rounding length and the first crossing}\label{sec:other-proofs}

Before comparing $\xi_a$ with square crossings, we bound the cost of restricting the wired boundary condition to a collar around a deterministic polygon. For a graph $D$ with a nonempty vertex set $\mathcal T$ designated for wiring, write
\[
 F_V^{\mathcal T}=\log(Z_V^{w(\mathcal T)}/Z_V^f)
\]
for every subgraph $V$ containing $\mathcal T$, including its isolated terminals. Given a deterministic polygon $P$ from the construction in Theorem~\ref{thm:upper} with parameter $N$, let $D=D(P)$ be the set of edges of $\Lambda_{3N}$ with midpoints outside $P$, and set $\mathcal T=\partial_{\mathrm v}D$. Partition the plane into half-open cells of side $r$, measuring distances between cell indices in the maximum norm. Let $W$ be the subgraph of $D$ induced by the vertices in cells at distance at most $100$ from some cell containing a terminal.

\begin{lemma}\label{lem:collar-cost}
For all sufficiently small $\eps>0$, all integers $r\ge\lceil\eps^{-2}\rceil$ and $N\ge r$, and every deterministic polygon $P$ from the construction in Theorem~\ref{thm:upper} with perimeter $\ell(P)\ge 8N$, we have $F_W^{\mathcal T}\le F_D^{\mathcal T}$ for every realization of the marks, and
\begin{equation}\label{eq:collar-cost}
 \E(F_D^{\mathcal T}-F_W^{\mathcal T})
 \le C_1\eps\sqrt{\log(e/h_r)}\,\ell(P).
\end{equation}
\end{lemma}

\begin{proof}
Let $A_r$ be the event that an open circuit in $\Lambda_{4r}\setminus\Lambda_r$ surrounds $\Lambda_r$. We first show that
\begin{equation}\label{eq:circuit-cost}
 \E\bigl[-\log\ph_{\Lambda_{16r},\eps U}^f(A_r)\bigr]
 \le C\eps r\sqrt{\log(e/h_r)}.
\end{equation}
We apply the finite-volume crossing comparison of \citet[Theorem~2]{KT2023} (see \citet[Proposition~8]{DT2020} for homogeneous FK measures) to the disorder-averaged free measures on $\Lambda_{2r}$, $\Lambda_{6r}$, and $\Lambda_{10r}$, restricted to $E(\Lambda_{2r})$. Each of these measures is positively associated by quenched FK association, monotonicity in the marks, and Harris's inequality for the product law, as in \citet{CS1999}.

To verify the required symmetric stochastic ordering, consider any lattice symmetry mapping one admissible placement of a nonconstant increasing event to another inside $\Lambda_{2r}$. Because such a symmetry shifts the center of the ambient square by at most $4r$ in the maximum norm, the image of each smaller square lies inside the next larger square, and the ordering follows from invariance of the mark law together with free domain monotonicity.

In $\Lambda_{2r}$, the short crossing of $[-r,r]\times[-2r,2r]$ has disorder-averaged probability at least $h_r$. Since the comparison function satisfies $f_{21}(x)=[1-(1-x)^{1/M}]^M\ge(x/M)^M$ for a universal constant $M$~\citep[Sections~5.1 and~6.1]{KT2023}, the long crossing of $[-2r,2r]\times[-r,r]$ in the free square $\Lambda_{10r}$ has disorder-averaged probability at least $c h_r^k$.

We cover the top strip $[-4r,4r]\times[2r,4r]$ by three copies of this rectangle centered at $(-2r,3r)$, $(0,3r)$, and $(2r,3r)$, each adjacent pair overlapping in a translate of $\Lambda_r$. By rotation and translation invariance, the vertical crossing of each overlap has disorder-averaged probability $h_r$ in the concentric free square of radius $2r$, and these two vertical crossings join the three horizontal crossings into a crossing of the strip. Repeating the construction by rotation on the other three sides, crossings of adjacent strips intersect in their common corner squares to form a circuit surrounding $\Lambda_r$. Since all comparison boxes lie inside $\Lambda_{16r}$, free domain monotonicity and positive association give $\E\ph_{\Lambda_{16r},\eps U}^f(A_r)\ge c h_r^{k'}$.

Set $Y=-\log\ph_{\Lambda_{16r},\eps U}^f(A_r)$. Since $0\le e^{-Y}\le 1$, splitting according to whether $e^{-Y}\ge c h_r^{k'}/2$ gives, for a constant $C_0>0$,
\[
 \PP\bigl(Y\le C_0\log(e/h_r)\bigr)\ge \exp\{-C_0\log(e/h_r)\}.
\]
Forcing a fixed circuit to be open shows that $Y$ is integrable. Differentiating $\log\ph_{\Lambda_{16r},\eps U}^f(A_r)$ with respect to $U_e$ gives $\eps$ times the difference between the open probabilities of $e$ conditional on $A_r$ and unconditionally, so $Y$ is $\eps$-Lipschitz in each mark. Revealing the $O(r^2)$ marks one at a time produces a martingale whose increments each have the conditional form $g(U)-\E g(U)$ for an $\eps$-Lipschitz function $g$. By the moment estimate in the proof of Lemma~\ref{lem:pf-fluct}, the conditional moment generating function of each increment is at most $e^{Ct^2\eps^2}$ for $|t|\le c/\eps$, uniformly over the previously revealed marks. Iterating this bound and applying Chernoff's inequality gives
\[
 \PP(Y\le\E Y-u)\le
 \exp\!\left[-c\min\!\left\{\frac{u^2}{\eps^2 r^2},\frac{u}{\eps}\right\}\right]
 \qquad(u\ge 0).
\]
If $u:=\E Y-C_0\log(e/h_r)>0$, comparing the two tail bounds yields
\[
 \exp\bigl\{-C_0\log(e/h_r)\bigr\}
 \le \PP\bigl(Y\le C_0\log(e/h_r)\bigr)
 = \PP(Y\le\E Y-u)
 \le \exp\!\left[-c\min\!\left\{\frac{u^2}{\eps^2 r^2},\frac{u}{\eps}\right\}\right],
\]
so $c\min\bigl\{u^2/(\eps^2 r^2),\,u/\eps\bigr\}\le C_0\log(e/h_r)$, and hence $u\le C\bigl(\eps\log(e/h_r)+\eps r\sqrt{\log(e/h_r)}\bigr)$. On the other hand, opening a prescribed horizontal row of $2r$ bonds produces a horizontal crossing, so the single-bond conditional lower bound and independence of the marks give
\[
 h_r \ge \left(\E\!\left[\frac{v_e}{q+v_e}\right]\right)^{2r} \ge e^{-Cr}.
\]
Since $r\ge\eps^{-2}$ and $\eps\le 1$, we have $\log(e/h_r)\le Cr\le C\eps^2 r^2$, and therefore
\[
 \E Y
 \le C\Bigl(\log(e/h_r)+\eps r\sqrt{\log(e/h_r)}\Bigr)
 \le C\eps r\sqrt{\log(e/h_r)},
\]
proving~\eqref{eq:circuit-cost}.

For each cell of side $r$, choose a primal vertex closest to its center and place a wired square of radius $20r+3$ centered at that vertex. Its free dual contains a square of radius $16r$ centered within one lattice spacing of the primal vertex, and a dual-open circuit realizing $A_r$ about this dual center surrounds the cell while staying within distance $4r+2$ of the cell center. By sign symmetry and free domain monotonicity, the expected negative logarithm of the probability of this surrounding dual-open circuit satisfies the same upper bound as in~\eqref{eq:circuit-cost}. Because this event is decreasing in the primal bonds at fixed marks, its probability under any boundary partition induced by a larger graph is at least its wired-square probability.

Next, for any induced subgraph $W'$ of $D$ containing $\mathcal T$, let $A$ be the event that no physical open path joins $\mathcal T$ to $V(D)\setminus V(W')$. We claim that, at fixed marks,
\begin{equation}\label{eq:wiring-collar}
 0\le F_D^{\mathcal T}-F_{W'}^{\mathcal T}\le-\log\ph_D^{w(\mathcal T)}(A).
\end{equation}
Indeed, let $k_{\mathcal T}$ count the physical open components meeting $\mathcal T$. Then $e^{F_V^{\mathcal T}}=\ph_V^f(q^{1-k_{\mathcal T}})$. Because the integrand increases whenever terminal components merge, free domain monotonicity gives the lower bound. For the upper bound, expose under $\ph_D^f$ all open components meeting $V(D)\setminus V(W')$ together with their closed edge boundaries. On the event $A$, the remaining free graph lies inside $W'$ and contains every terminal, so the conditional expectation of $q^{1-k_{\mathcal T}}$ is at most $e^{F_{W'}^{\mathcal T}}$. Thus
\[
 e^{F_D^{\mathcal T}}\ph_D^{w(\mathcal T)}(A)
 =\ph_D^f\bigl(q^{1-k_{\mathcal T}}\one_A\bigr)
 \le e^{F_{W'}^{\mathcal T}},
\]
which establishes~\eqref{eq:wiring-collar}. Taking $W'=W$ gives the pointwise bound $F_W^{\mathcal T}\le F_D^{\mathcal T}$.

Now consider the collar subgraph $W$ of $D=D(P)$ defined above. Every path from $\mathcal T$ to $V(D)\setminus V(W)$ meets a cell at distance $50$ from some cell containing a terminal, and for each such cell meeting $D$, the wired square of radius $20r+3$ chosen above lies inside $D$ once $r$ is sufficiently large (as holds for all sufficiently small $\eps$ since $r\ge\lceil\eps^{-2}\rceil$): it meets $D$ and contains no terminal, while the first missing edge along any lattice path leaving $D$ has an endpoint in $\mathcal T$.

Let $\mathcal Q$ be the collection of cells meeting $D$ that lie at distance $50$ from some cell containing a terminal. Because all terminals lie within two lattice spacings of $\partial P$ or $\partial_{\mathrm v}\Lambda_{3N}$, covering these two curves by balls with centers spaced at arclength $r$ (whose $55r$-enlargements each cover only a bounded number of cells) gives $|\mathcal Q|\le C\bigl(1+(\ell(P)+N)/r\bigr)$. For each $Q\in\mathcal Q$, let $E_Q$ be the event that a dual-open circuit surrounds $Q$ within its chosen wired square of radius $20r+3$ contained in $D$. Then $\bigcap_{Q\in\mathcal Q} E_Q\subseteq A$, where $A$ is the event in~\eqref{eq:wiring-collar} for $W'=W$. Since the events $E_Q$ are decreasing, positive association at fixed marks gives
\[
 \ph_D^{w(\mathcal T)}(A)
 \ge \ph_D^{w(\mathcal T)}\!\left(\bigcap_{Q\in\mathcal Q} E_Q\right)
 \ge \prod_{Q\in\mathcal Q} \ph_D^{w(\mathcal T)}(E_Q).
\]
Applying~\eqref{eq:wiring-collar} with $W'=W$, taking expectations, and using~\eqref{eq:circuit-cost} together with $N\ge r$ and $\ell(P)\ge 8N$, we obtain
\begin{align*}
 \E(F_D^{\mathcal T}-F_W^{\mathcal T})
 &\le \E\bigl[-\log\ph_D^{w(\mathcal T)}(A)\bigr]
  \le \sum_{Q\in\mathcal Q}\E\bigl[-\log\ph_D^{w(\mathcal T)}(E_Q)\bigr] \\*
 &\le C\left(1+\frac{\ell(P)+N}{r}\right)\eps r\sqrt{\log(e/h_r)} \\*
 &\le C_1\eps\sqrt{\log(e/h_r)}\,\ell(P),
\end{align*}
which proves~\eqref{eq:collar-cost}.
\end{proof}

Combining Lemma~\ref{lem:collar-cost} with the polygon construction of Theorem~\ref{thm:upper} gives the following finite-size criterion.

\begin{lemma}\label{lem:finite-size-crit}
For every fixed $a\in(0,\Delta_*)$ and all sufficiently small $\eps>0$, every integer $r\ge\lceil\eps^{-2}\rceil$ satisfies
\begin{equation}\label{eq:finite-size-crit}
 \xi_a \le r\exp\Bigl\{C_a[\log(e/h_r)]^{2/3}\Bigr\}.
\end{equation}
\end{lemma}

\begin{proof}
Fix $r\ge\lceil\eps^{-2}\rceil$. We use the polygon construction and acceptance rule from Steps~1--3 of the proof of Theorem~\ref{thm:upper}, with $0<\tau<1/4$ and $j$ generations (to be chosen below), placing the query sets farther inside the caps so that they avoid the final collar $W$ from Lemma~\ref{lem:collar-cost}. The estimate~\eqref{eq:collar-cost} will then replace the deterministic boundary bound used in Step~4 of that proof.

On each side of length $4s$, we query the horizontal bonds whose midpoints lie at distance at least $c_0\tau s$ from the complement of its cap. For a sufficiently small absolute constant $c_0>0$, the retained region contains a copy of the cap scaled by $1/2$. After removing a further boundary strip of width one, the unit-cell count from Step~1 of Theorem~\ref{thm:upper} still gives at least $c\tau s^2$ horizontal bond midpoints whenever $\tau s$ is sufficiently large.

Suppose for contradiction that $\Delta_{6N+2}>a$. At each proposal, hold the geometry fixed. For every queried bond $e$, comparison with a translate of $\Lambda_{6N+2}$ centered at its left endpoint gives $\E d_D(e;\eps U)>a$ under the product law of the marks. Apply~\eqref{eq:cap-gain} to these bonds with the acceptance rule $\pi_T$. Bonds queried in earlier accepted caps lie outside the current $D$, while those queried in earlier rejected caps lie in the smaller candidate $D'$. By the monotonicity argument of Step~3 of Theorem~\ref{thm:upper},~\eqref{eq:cap-gain} remains valid conditional on all preceding acceptances and rejections. Since $a$ is fixed, the conditional expected increase in $-\widehat F_D$ is at least $c_a\eps\sqrt{\tau}\,s$ per proposal, while acceptance increases the perimeter by at most $\tau^2s$.

Set $N=\lceil C_2r\,16^{j+2}/\tau\rceil$ with $C_2$ sufficiently large. At every proposal we have $s\ge cN4^{-j}$, so $\tau s$ satisfies the counting bound above. By the cap separation property from Step~1 of Theorem~\ref{thm:upper}, every accepted cap remains inside the final polygon and every rejected cap remains outside it. Each queried midpoint therefore lies at distance at least $c_0\tau s$ from the final polygon boundary and at least $N-O(1)$ from $\partial_{\mathrm v}\Lambda_{3N}$. By our choices of $s$ and $N$, both distances exceed the width of the final collar $W$ of $100$ cells of side $r$ (including one lattice spacing for bond endpoints), so $W$ contains no queried bond.

Fix the final sequence of acceptances and rejections, which determines $D$, $\mathcal T$, $W$, and all query sets. The event that this sequence occurs is measurable with respect to the queried signs and the independent decision uniform random variables. Because these are independent of the marks in the fixed collar $W$, conditioning on the sequence leaves those marks with law $\nu^{\otimes |E(W)|}$. Using the pointwise bound $F_W^{\mathcal T}\le F_D^{\mathcal T}$ from Lemma~\ref{lem:collar-cost}, we obtain
\[
 \E[-\widehat F_D\mid\text{history}]
 \le \E F_D^{\mathcal T}-\E[F_W^{\mathcal T}\mid\text{history}]
 = \E(F_D^{\mathcal T}-F_W^{\mathcal T}),
\]
where the unconditioned expectations are taken under the original product law for these fixed graphs, and the final expression is bounded by~\eqref{eq:collar-cost}.

Since the initial perimeter is $8N$ and the initial centered free energy has mean zero, summing over all proposals and averaging over the marks and auxiliary randomness gives, for the final graph $D$,
\[
 c_a\eps\sqrt{\tau}\,\E\!\sum_{\text{proposals}}s
 \le \E[-\widehat F_D]
 \le C_1\eps\sqrt{\log(e/h_r)}
       \left(8N+\tau^2\E\!\sum_{\text{proposals}}s\right).
\]
Choose $\tau=c'_a[\log(e/h_r)]^{-1/3}$ with $c'_a>0$ small enough that $\tau<1/4$ and the term containing $\tau^2$ can be absorbed into the left-hand side. Because the side lengths $4s$ sum to at least $8N$ in each generation, it follows that
\[
 c_a\sqrt{\tau}\,Nj
 \le 8C_1N\sqrt{\log(e/h_r)},
 \qquad
 j\le C_a[\log(e/h_r)]^{2/3}.
\]
Taking $j$ to be the first integer strictly larger than this bound forces $\Delta_{6N+2}\le a$. With this choice of $j$, we have $\xi_a\le 6N+2$ and
\[
 \log\frac{6N+2}{r}
 \le C(1+j)+\log(1/\tau)
 \le C_a[\log(e/h_r)]^{2/3},
\]
which proves~\eqref{eq:finite-size-crit}.
\end{proof}

\begin{proof}[Proof of Theorem~\ref{thm:crossing}]
Recall the free central bond density $\rho_u^f(0)$ at zero common shift from Section~\ref{sec:results}. We first show that for all integers $u<v\le 2u$,
\begin{equation}\label{eq:rho-increments}
 1-\Delta_u\le 2\rho_u^f(0)\le 1-\Delta_{u+1},
 \qquad 0\le\rho_v^f(0)-\rho_u^f(0)\le 4\sqrt{h_u}.
\end{equation}
To establish the first pair of inequalities, remove the perimeter self-loops of the wired square $\Lambda_u$ and pass to the dual graph on its bounded faces. The isometry $(x,y)\mapsto(y+1/2,1/2-x)$ maps the dual of $e_0$ to $e_0$ and this face square onto $D_u=[1-u,u]^2\cap\Z^2$. Since $D_u\subset\Lambda_u\subset D_{u+1}\subset\Lambda_{u+1}$, sign symmetry of the marks and free domain monotonicity give
\begin{align*}
 1-\Delta_u
 &= \rho_u^f(0)+\E\ph^f_{D_u,\eps U}(X_{e_0}) \le 2\rho_u^f(0), \\*
 2\rho_u^f(0)
 &\le \rho_u^f(0)+\E\ph^f_{D_{u+1},\eps U}(X_{e_0})
 \le \rho_{u+1}^f(0)+\E\ph^f_{D_{u+1},\eps U}(X_{e_0})
 = 1-\Delta_{u+1}.
\end{align*}

For the increment bound in~\eqref{eq:rho-increments}, hold the marks fixed and expose the bonds outside $\Lambda_u$ under $\ph_{\Lambda_v,\eps U}^f$. We couple the resulting conditional law on $\Lambda_u$ above $\ph_{\Lambda_u,\eps U}^f$ by exploring inward from $\partial_{\mathrm v}\Lambda_u$ using common uniform random variables and adding every vertex reached through an open bond in the upper configuration. By FK comparison, the two configurations remain ordered at each inspection. Upon termination, the explored set has a closed edge boundary in both configurations, so the remaining free configurations may be coupled identically. A discrepancy at $e_0$ therefore requires an open path in $\Lambda_u$ from $0$ to $\partial_{\mathrm v}\Lambda_u$ in the upper configuration. After averaging over both the exposed exterior bonds and the marks, lattice symmetry assigns the same probability $\alpha$ to an open path in $\Lambda_u$ connecting $0$ to any specified side. Because paths to the left and right sides together form a crossing entirely within $\Lambda_u$, positive association and free domain monotonicity give
\[
 \alpha^2 \le \E\ph^f_{\Lambda_v,\eps U}(H_u) \le \E\ph^f_{\Lambda_{2u},\eps U}(H_u) = h_u.
\]
A union bound over the four sides gives $0\le\rho_v^f(0)-\rho_u^f(0)\le 4\alpha\le 4\sqrt{h_u}$, proving~\eqref{eq:rho-increments}.

Fix $0<b<\min\{b_0,c_{q,\nu}\}$, where $b_0$ is the constant in Proposition~\ref{prop:protecting-circuits} and $c_{q,\nu}$ is the lower-bound constant in~\eqref{eq:scale}. We claim that for all sufficiently large $u$ and all sufficiently small $\eps>0$,
\begin{equation}\label{eq:early-crossing}
 h_u\le Ce^{-cu}+Ce^{-c/\eps^2},
 \qquad u\le e^{b\eps^{-4/3}}.
\end{equation}
Indeed, cover the vertical midline of $\Lambda_u$ by a bounded number of squares $z+\Lambda_{\lfloor u/10\rfloor}$ centered on that line. Any horizontal crossing of $\Lambda_u$ joins at least one such square to the right side of $\Lambda_u$. Such a path starts strictly inside the inner square of the protecting annulus about $z$ with parameter $u$ and ends beyond its outer square, ruling out a dual-open protecting circuit there. For each such connection event, free domain monotonicity allows us to enlarge the ambient free square to $z+\Lambda_{3u+2}$, whose radius lies within the range of Proposition~\ref{prop:protecting-circuits} for all sufficiently small $\eps>0$ since $b<b_0$. Summing over the finitely many translates gives~\eqref{eq:early-crossing}.

Inverting~\eqref{eq:finite-size-crit} gives
\begin{equation}\label{eq:crossing-tail}
 h_u\le e\exp\bigl\{-c_a[\log(\xi_a/u)]^{3/2}\bigr\},
 \qquad \lceil\eps^{-2}\rceil\le u\le\xi_a .
\end{equation}
Set $r_{\mathrm{start}}=\lfloor e^{b\eps^{-4/3}}\rfloor$. For all sufficiently small $\eps>0$, this radius exceeds $\lceil\eps^{-2}\rceil$, and~\eqref{eq:scale} implies $r_{\mathrm{start}}/\xi_a\to 0$. Since $r_{\mathrm{start}}+1\le e^{b_0\eps^{-4/3}}$, applying~\eqref{eq:local-pure-limit} to $\{X_{e_0}=1\}$ under both boundary conditions gives $\Delta_{r_{\mathrm{start}}+1}\to\Delta_*$. Combining this with $\Delta_{\xi_a}\le a$ and~\eqref{eq:rho-increments}, we obtain
\[
 \rho_{\xi_a}^f(0)-\rho_{r_{\mathrm{start}}}^f(0)
 \ge \frac{\Delta_{r_{\mathrm{start}}+1}-\Delta_{\xi_a}}{2}
 \ge \frac{\Delta_*-a}{4}
\]
for all sufficiently small $\eps>0$.

Define $r_0=r_{\mathrm{start}}$ and $r_{i+1}=\min(2r_i,\xi_a)$ up to the first index $m$ with $r_m=\xi_a$. For any fixed integer $J\ge 1$,~\eqref{eq:rho-increments} yields
\begin{align*}
 \frac{\Delta_*-a}{4}
 \le \rho_{\xi_a}^f(0)-\rho_{r_{\mathrm{start}}}^f(0)
 &= \sum_{i=0}^{m-1}\bigl(\rho_{r_{i+1}}^f(0)-\rho_{r_i}^f(0)\bigr) \\*
 &\le \sum_{r_i<2^{-J}\xi_a} 4\sqrt{h_{r_i}}
      + \sum_{2^{-J}\xi_a\le r_i<\xi_a} 4\sqrt{h_{r_i}}.
\end{align*}
Because each dyadic shell $[2^{-k-1}\xi_a,2^{-k}\xi_a)$ contains at most two starting radii $r_i$,~\eqref{eq:crossing-tail} gives
\[
 \sum_{r_i<2^{-J}\xi_a} 4\sqrt{h_{r_i}}
 \le \sum_{k\ge J} 8\sqrt{e}\exp\bigl\{-\tfrac{1}{2}c_a(k\log 2)^{3/2}\bigr\}
 \le C\sum_{k\ge J}\exp(-c'_a k^{3/2}).
\]
Choose $J$ large enough that the right-hand side is strictly less than $(\Delta_*-a)/8$. Then $\sum_{2^{-J}\xi_a\le r_i<\xi_a} 4\sqrt{h_{r_i}}\ge (\Delta_*-a)/8$, and since this sum has at most $J+2$ terms, at least one starting radius $r=r_i\in[2^{-J}\xi_a,\xi_a]$ satisfies
\[
 4\sqrt{h_r}\ge \frac{\Delta_*-a}{8(J+2)}.
\]
Setting $d_a=[(\Delta_*-a)/(32(J+2))]^2$, we obtain $h_r\ge d_a$, and $r\ge R_0$ holds for all sufficiently small $\eps>0$. Since $\ph_{\Lambda_{2r},\eps U}^f(H_r)\in[0,1]$ has mean $h_r\ge d_a$, it is at least $d_a/2$ with probability at least $d_a/2$.

It follows that $\zeta_\delta\le\xi_a$ for every $\delta\in(0,d_a]$. For the reverse bound,~\eqref{eq:finite-size-crit} implies that every integer $u\ge\lceil\eps^{-2}\rceil$ with $h_u\ge\delta$ satisfies $u\ge\xi_a\exp\{-C_a[\log(e/\delta)]^{2/3}\}$. On the range $R_0\le u<\lceil\eps^{-2}\rceil$, the estimate~\eqref{eq:early-crossing} gives $h_u<\delta$ for all sufficiently small $\eps>0$ once $u$ exceeds a fixed radius depending on $\delta$. At the finitely many remaining radii, we have $h_u(0)<\delta/4$ by the choice of $R_0$, so finite-volume continuity gives $h_u(\eps)<\delta$ there as well. This proves~\eqref{eq:crossing-comp}, and the logarithmic consequence follows from Theorem~\ref{thm:rounding}.

Finally, for any fixed $a_1,a_2\in(0,\Delta_*)$, choose $\delta\in(0,\min(d_{a_1},d_{a_2})]$ and a common cutoff $R_0$. Comparing both $\xi_{a_1}$ and $\xi_{a_2}$ with the same $\zeta_\delta$ via~\eqref{eq:crossing-comp} proves the last assertion.
\end{proof}

\begin{proof}[Proof of Corollary~\ref{cor:spin}]
At fixed marks and under boundary condition $b\in\{f,w\}$ on $\Lambda_R$, let $s_R^b(\eps U)$ be the probability that the endpoints of $e_0$ have the same Potts spin (with monochromatic boundary conditions for $b=w$ and free boundary conditions for $b=f$). Under the Edwards--Sokal coupling~\citep{ES1988}, $e_0$ is open with probability $p_{e_0}$ when its endpoint spins agree and closed otherwise, so $\ph_{\Lambda_R,\eps U}^b(X_{e_0})=p_{e_0}s_R^b(\eps U)$. Subtracting the two boundary conditions gives $s_R=\E\bigl[d_{\Lambda_R}(e_0;\eps U)/p_{e_0}\bigr]$. Since $0\le d_{\Lambda_R}(e_0;\eps U)\le 1$ and $p_*/p_{e_0}-1=(e^{-\eps U_{e_0}}-1)/(1+\sqrt{q})$, we obtain, for all $\eps\le\kappa/2$ uniformly in $R$,
\begin{align*}
 |p_*s_R-\Delta_R|
 &= \left|\E\Bigl[\Bigl(\frac{p_*}{p_{e_0}}-1\Bigr)d_{\Lambda_R}(e_0;\eps U)\Bigr]\right| \\*
 &\le \E\left|\frac{p_*}{p_{e_0}}-1\right|
  = \frac{1}{1+\sqrt{q}}\,\E\bigl|e^{-\eps U_{e_0}}-1\bigr|
  \le C_q\eps\,\E\bigl[|U|e^{\kappa|U|/2}\bigr].
\end{align*}
For any fixed $\eta>0$ satisfying $0<\theta\Delta_*-\eta<\theta\Delta_*+\eta<\Delta_*$, it follows that
\[
 \xi_{\theta\Delta_*+\eta}\le\xi_\theta^{\mathrm{spin}}\le\xi_{\theta\Delta_*-\eta}
\]
for all sufficiently small $\eps>0$. By Theorem~\ref{thm:crossing}, both bounds are comparable to $\xi_{\theta\Delta_*}$, proving the corollary.
\end{proof}

\section{Boundary free-energy fluctuations}\label{sec:fluctuations-proof}

The variance of the linearization error of $F_R$ can be bounded by resampling one mark at a time.

\begin{lemma}\label{lem:resampling}
Let $z_e\in[0,1]$ be deterministic constants for each $e\in E_R$. Then, for all $0<\eps\le 1$,
\begin{equation}\label{eq:var-G-bound}
 \frac{\Var\bigl(F_R-\eps\sum_{e\in E_R}z_eU_e\bigr)}{\eps^2|E_R|}
 \le C_\nu\left(\frac{1}{|E_R|}\sum_{e\in E_R}\E|d_{\Lambda_R}(e;\eps U)-z_e|^2+\eps^2\right).
\end{equation}
If $z_e=0$ for every $e\in E_R$, then for all sufficiently small $\eps>0$,
\begin{equation}\label{eq:variance-local-gaps}
 V_R(\eps)\le \frac{C_\nu}{|E_R|}\sum_{e\in E_R}\E d_{\Lambda_R}(e;\eps U)^2.
\end{equation}
\end{lemma}

\begin{proof}
Set $G=F_R-\eps\sum_{e\in E_R}z_e U_e$. For a fixed edge $e\in E_R$, replace $U_e$ by an independent copy $U_e'$ to form the environment $U^{(e)}$, hold all other marks fixed, and write $\E_e$ for expectation over $(U_e,U_e')$ conditional on the remaining marks. Let $\rho_b(u)$ denote the open probability at $e$ when $U_e=u$ under boundary condition $b$, and put $d(u)=\rho_w(u)-\rho_f(u)$. By the single-edge identity~\eqref{eq:single-edge} and the chain rule,
\[
 d'(u)=\eps(1-\rho_w(u)-\rho_f(u))d(u),
\]
so in particular $|d(u)-d(0)|\le\eps|u|$. Integrating $\partial_u G=\eps(d(u)-z_e)$ from $U_e'$ to $U_e$ gives
\begin{align*}
 |G(U)-G(U^{(e)})|
 &= \left|\int_{U_e'}^{U_e}\eps\bigl(d(u)-z_e\bigr)\,du\right| \\*
 &\le \eps |U_e-U_e'|\bigl(|d(0)-z_e|+\eps(|U_e|+|U_e'|)\bigr).
\end{align*}
Conditional on the remaining marks, $d(0)$ is fixed and satisfies
\[
 |d(0)-z_e|^2
 \le 2\E_e|d(U_e)-z_e|^2 + 2\E_e|d(U_e)-d(0)|^2
 \le 2\E_e|d(U_e)-z_e|^2 + 2\eps^2\E U_e^2.
\]
Squaring the bound on $|G(U)-G(U^{(e)})|$ and using the finite fourth moment of the marks, we obtain
\begin{align*}
 \E_e|G(U)-G(U^{(e)})|^2
 &\le 2\eps^2\E\bigl[|U_e-U_e'|^2\bigr]|d(0)-z_e|^2
      + 2\eps^4\E\bigl[|U_e-U_e'|^2(|U_e|+|U_e'|)^2\bigr] \\*
 &\le C_\nu\eps^2\bigl(\E_e|d_{\Lambda_R}(e;\eps U)-z_e|^2+\eps^2\bigr).
\end{align*}
Averaging over the remaining marks, summing over $e\in E_R$, and applying the resampling form of the Efron--Stein inequality~\citep{Steele1986} proves~\eqref{eq:var-G-bound}.

When $z_e=0$ for every $e\in E_R$, the differential identity for $d'$ gives the multiplicative bound $e^{-\eps|u|}d(0)\le d(u)\le e^{\eps|u|}d(0)$, and hence
\[
 |F_R(U)-F_R(U^{(e)})|\le\eps|U_e-U_e'|\exp\{\eps(|U_e|+|U_e'|)\}d(0).
\]
For all sufficiently small $\eps>0$, the exponential moment of the marks bounds $\E\bigl[|U_e-U_e'|^2\exp\{2\eps(|U_e|+|U_e'|)\}\bigr]$ uniformly and ensures $\E e^{-2\eps|U_e|}\ge c_\nu>0$. Since $\E_e d(U_e)^2\ge d(0)^2\E e^{-2\eps|U_e|}$, squaring and taking $\E_e$ gives
\begin{align*}
 \E_e|F_R(U)-F_R(U^{(e)})|^2
 &\le C_\nu\eps^2 d(0)^2 \\*
 &\le \frac{C_\nu\eps^2}{\E e^{-2\eps|U_e|}}\,\E_e\bigl[d(U_e)^2\bigr]
 \le C_\nu'\eps^2\,\E_e\bigl[d_{\Lambda_R}(e;\eps U)^2\bigr].
\end{align*}
Averaging over the remaining marks, summing over $e\in E_R$, and applying the Efron--Stein inequality gives~\eqref{eq:variance-local-gaps}.
\end{proof}

\begin{proof}[Proof of Theorem~\ref{thm:fluctuations}]
By~\eqref{eq:var-G-bound}, it suffices to prove that, as $R\to\infty$ and $\eps\downarrow 0$,
\begin{equation}\label{eq:bond-gap-L2}
 \frac{1}{|E_R|}\sum_{e\in E_R}\E|d_{\Lambda_R}(e;\eps U)-z|^2\longrightarrow 0,
 \qquad z=\begin{cases}
 \Delta_* & \text{if }R/\xi_a(\eps)\to 0,\\
 0 & \text{if }R/\xi_a(\eps)\to\infty .
 \end{cases}
\end{equation}
Extend the i.i.d.\ marks to the entire lattice. For each edge $e\in E_R$, translate $\Lambda_k$ (and rotate it if $e$ is vertical) so that $e_0$ maps to $e$ with the origin at its left or lower endpoint. The corresponding square of radius $2R+2$ contains $\Lambda_R$, so domain monotonicity~\eqref{eq:basic-b-d} gives $\E d_{\Lambda_R}(e;\eps U)\ge\Delta_{2R+2}(\eps)$. For $1\le k\le R$, the translated square of radius $k$ lies inside $\Lambda_R$ except on a fraction at most $Ck/R$ of the edges in $E_R$. On each such interior edge, the smaller square bounds $d_{\Lambda_R}(e;\eps U)$ from above by a random variable with the law of $d_{\Lambda_k}(e_0;\eps U)$.

Suppose first that $R/\xi_a(\eps)\to 0$. For every fixed $b\in(0,\Delta_*)$, Theorem~\ref{thm:crossing} ensures that $2R+2<\xi_b(\eps)$ eventually, and therefore $\liminf\inf_{e\in E_R}\E d_{\Lambda_R}(e;\eps U)\ge\Delta_*$. The interior-edge upper bound together with $0\le d_{\Lambda_R}\le 1$ gives, for $1\le k\le R$,
\[
 \frac{1}{|E_R|}\sum_{e\in E_R}\E\bigl(d_{\Lambda_R}(e;\eps U)-\Delta_*\bigr)_+
 \le \E\bigl(d_{\Lambda_k}(e_0;\eps U)-\Delta_*\bigr)_+ + Ck/R .
\]
For each fixed $k$, finite-volume continuity and bounded convergence imply that the right-hand side converges to $\Delta_k(0)-\Delta_*$ as $R\to\infty$ and $\eps\downarrow 0$, which vanishes as $k\to\infty$. Since $|d_{\Lambda_R}(e;\eps U)-\Delta_*|\le 1$ and $|x|=2x_+-x$, we have
\begin{align*}
 \frac{1}{|E_R|}\sum_{e\in E_R}\E|d_{\Lambda_R}(e;\eps U)-\Delta_*|^2
 &\le \frac{1}{|E_R|}\sum_{e\in E_R}\E|d_{\Lambda_R}(e;\eps U)-\Delta_*| \\*
 &= \frac{2}{|E_R|}\sum_{e\in E_R}\E\bigl(d_{\Lambda_R}(e;\eps U)-\Delta_*\bigr)_+
    \\*
 &\quad- \frac{1}{|E_R|}\sum_{e\in E_R}\bigl(\E d_{\Lambda_R}(e;\eps U)-\Delta_*\bigr).
\end{align*}
Combining this identity with the lower bound on the mean gap and letting $R\to\infty$, $\eps\downarrow 0$, and then $k\to\infty$ proves~\eqref{eq:bond-gap-L2} in the small-scale regime.

Suppose next that $R/\xi_a(\eps)\to\infty$, and set $k=\lfloor\sqrt{R\xi_a(\eps)}\rfloor$, so that $k/\xi_a(\eps)\to\infty$ and $k/R\to 0$. For each fixed $b\in(0,\Delta_*)$, Theorem~\ref{thm:crossing} implies $k\ge\xi_b(\eps)$ and hence $\Delta_k(\eps)\le b$ for all sufficiently small $\eps>0$. Letting $b\downarrow 0$ gives $\Delta_k(\eps)\to 0$. Using $d_{\Lambda_R}^2\le d_{\Lambda_R}$ on the interior edges then gives
\[
 \frac{1}{|E_R|}\sum_{e\in E_R}\E d_{\Lambda_R}(e;\eps U)^2
 \le \Delta_k(\eps)+Ck/R\longrightarrow 0,
\]
which completes the proof of~\eqref{eq:bond-gap-L2}.

Since the marks are centered, applying~\eqref{eq:var-G-bound} with $z_e=z$ from~\eqref{eq:bond-gap-L2} gives the $L^2$ limits~\eqref{eq:fluc-below} and~\eqref{eq:fluc-above}, together with the stated variance limits. In the small-scale regime, the i.i.d.\ central limit theorem for the independent sum in~\eqref{eq:fluc-below} and the $L^2$ approximation give the Gaussian limit in law. Convergence of the second moments then implies convergence in $2$-Wasserstein distance.
\end{proof}

\begin{proof}[Proof of Corollary~\ref{cor:var-length}]
Since $\xi_a(\eps)\to\infty$, applying~\eqref{eq:fluc-above} at $R=\xi_a(\eps)^2$ shows that $r_\theta(\eps)$ is finite for all sufficiently small $\eps>0$.

For any fixed $R\ge 1$, set $z_e=d_{\Lambda_R}(e;\mathbf 0)$, the pure bond gap with every mark set to zero. By finite-volume continuity in~\eqref{eq:var-G-bound}, the centered error divided by $\eps\sqrt{|E_R|}$ tends to zero in $L^2$, so the variance of the normalized linear term gives
\[
 \lim_{\eps\downarrow 0}V_R(\eps)
 =\frac{\sigma^2}{|E_R|}\sum_{e\in E_R}d_{\Lambda_R}(e;\mathbf 0)^2\ge\sigma^2\Delta_*^2 ,
\]
where the inequality follows by enclosing $\Lambda_R$ in arbitrarily large pure squares with distinguished edge $e$ and applying domain monotonicity.

If $r_\theta/\xi_a\to 0$ along some sequence, passing to a further subsequence along which $r_\theta$ is either constant or tends to infinity contradicts $V_{r_\theta}\le\theta<\sigma^2\Delta_*^2$, via the fixed-radius limit in the first case and~\eqref{eq:fluc-below} in the second. If instead $r_\theta/\xi_a\to\infty$ along a sequence, set $s=\lfloor\sqrt{r_\theta\xi_a}\rfloor$. Then eventually $s<r_\theta$ and $s/\xi_a\to\infty$, so $V_s>\theta$ by the definition of $r_\theta$, contradicting~\eqref{eq:fluc-above}.
\end{proof}

\begin{remark}
Applying the interior-square comparison from the proof of Theorem~\ref{thm:fluctuations} to~\eqref{eq:variance-local-gaps} gives the finite-volume variance bound
\begin{equation}\label{eq:fv-var-bound}
 V_R(\eps)\le C_\nu\inf_{1\le k\le R,\,k\in\N}\bigl(\Delta_k(\eps)+k/R\bigr),
\end{equation}
for all sufficiently small $\eps>0$ and every integer $R\ge 1$.
\end{remark}

\section{Thermodynamic response and rounding width}\label{sec:width-proof}

The lower bound on the half-width uses a finite-volume estimate for the response of an increasing observable to a uniform log-activity shift.

\begin{lemma}\label{lem:shift-response}
Assume the mark law of Theorem~\ref{thm:rounding} with $\E e^{\kappa|U|}<\infty$, and let $0<\eps\le\min(1,\kappa/2)$. On any finite edge set $D$ with a fixed boundary condition, let $Y$ be an increasing function of the FK configuration taking values in $[0,1]$, and set $G(t)=\E\ph_{D,t+\eps U}(Y)$. Then, for all $t\in\R$,
\begin{equation}\label{eq:shift-response}
 0\le G'(t)=\sum_{i\in D}\E\Cov_{\ph_{D,t+\eps U}}(Y,X_i)
 \le C_\nu\sqrt{|D|}/\eps .
\end{equation}
\end{lemma}

\begin{proof}
Summing~\eqref{eq:single-edge} over all edges gives the identity in~\eqref{eq:shift-response}, and positive association implies the lower bound.

To establish the upper bound, fix an edge $i\in D$ and all marks other than $U_i$. When $U_i=u$, write $\rho_i(u)=\ph_{D,t+\eps U}(X_i)$, $f_i(u)=\ph_{D,t+\eps U}(Y)$, and $C_i(u)=\Cov_{\ph_{D,t+\eps U}}(Y,X_i)$, and let $\delta_i\ge 0$ be the difference between the conditional expectations of $Y$ given $X_i=1$ and $X_i=0$, which is independent of $u$. By~\eqref{eq:single-edge},
\begin{align*}
 f_i'(u) &= \eps C_i(u)\ge 0,
 \qquad C_i(u)=\rho_i(u)\bigl(1-\rho_i(u)\bigr)\delta_i, \\*
 \rho_i'(u) &= \eps\rho_i(u)\bigl(1-\rho_i(u)\bigr),
 \qquad C_i'(u)=\eps\bigl(1-2\rho_i(u)\bigr)C_i(u).
\end{align*}
Since $|1-2\rho_i(u)|\le 1$, it follows that
\[
 e^{-\eps|u|}C_i(0)\le C_i(u)\le e^{\eps|u|}C_i(0),
\]
and hence $\E_{U_i}[C_i(U_i)]\le C_\nu C_i(0)$ by the exponential moment assumption. Choose $x<y$ such that $\PP(U\le x)\PP(U\ge y)>0$, and put $K_i=\one_{\{U_i\ge y\}}$. For an independent copy $U_i'$ of $U_i$, the integrand below is nonnegative, so restricting to the two orderings in which one mark is at most $x$ and the other is at least $y$ gives
\begin{align*}
 \Cov_{U_i}\bigl(f_i(U_i),K_i\bigr)
 &= \tfrac12\E_{U_i,U_i'}\bigl[(f_i(U_i)-f_i(U_i'))(K_i-\one_{\{U_i'\ge y\}})\bigr] \\*
 &\ge \PP(U\le x)\PP(U\ge y)\bigl(f_i(y)-f_i(x)\bigr) \\*
 &\ge c_\nu\eps C_i(0)
 \ge c'_\nu\eps\,\E_{U_i}[C_i(U_i)],
\end{align*}
where the penultimate inequality integrates $f_i'(u)=\eps C_i(u)\ge\eps e^{-\eps|u|}C_i(0)$ over $[x,y]$. Because $K_i$ is independent of the other marks, we have $\E\bigl[\Cov_{U_i}(f_i(U_i),K_i)\bigr]=\Cov_U\bigl(\ph_{D,t+\eps U}(Y),K_i\bigr)$. Averaging over the remaining marks, summing over $i\in D$, and applying the Cauchy--Schwarz inequality gives
\begin{align*}
 c'_\nu\eps G'(t)
 &= c'_\nu\eps\sum_{i\in D}\E\bigl[C_i(U_i)\bigr]
  \le \sum_{i\in D}\E\bigl[\Cov_{U_i}\bigl(f_i(U_i),K_i\bigr)\bigr] \\*
 &= \Cov_U\!\left(\ph_{D,t+\eps U}(Y),\sum_{i\in D}K_i\right)
  \le \sqrt{\Var_U\bigl(\ph_{D,t+\eps U}(Y)\bigr)\Var_U\!\left(\sum_{i\in D}K_i\right)}
  \le \tfrac14\sqrt{|D|},
\end{align*}
since $\ph_{D,t+\eps U}(Y)\in[0,1]$ and the independent indicators $K_i$ have total variance at most $|D|/4$. This proves~\eqref{eq:shift-response}.
\end{proof}

\begin{proof}[Proof of Theorem~\ref{thm:width}]
\textbf{Step 1: Existence and differentiability of the pressure.}
Fix $0<\eps\le 1$. Since $\E|U|<\infty$, the activities $v_e(t)=\sqrt q\exp(t+\eps U_e)$ satisfy $\E\log(1+v_e(t))\le C_T$ uniformly in $\eps\in(0,1]$ and $|t|\le T$. For each integer $n\ge 2$, let $\Pi_n(t)$ denote the expected free log partition function per vertex in a square with $n$ vertices on each side. Tiling an $M\times M$ square by $\lfloor M/n\rfloor^2$ disjoint $n\times n$ squares leaves $O(Mn)$ isolated vertices, each contributing $\log q$, while restoring the $O(M^2/n+Mn)$ missing edges increases the log partition function by at most $\sum_e\log(1+v_e(t))$ summed over those edges. Hence, for every $n\ge 2$,
\[
 \Pi_n(t)\le \liminf_{M\to\infty}\Pi_M(t)
 \le \limsup_{M\to\infty}\Pi_M(t)\le \Pi_n(t)+C_T/n .
\]
It follows that $\Pi_n(t)$ converges as $n\to\infty$ with error at most $C_T/n$. Since the square has $2n(n-1)$ edges and $\Pi_n(t)\le\log q+2C_T$, the pressure per edge converges to half the per-vertex limit with error $O(C_T/n)$. For $n=2L+1$, wiring the boundary changes the log partition function by at most $|\partial_{\mathrm v}\Lambda_L|\log q$. Both boundary conditions therefore give the same limiting pressure $P_\eps$, with
\begin{equation}\label{eq:pressure-rate}
 |P_L^b(t)-P_\eps(t)|\le C_T/L,
 \qquad |t|\le T,\quad b\in\{f,w\}.
\end{equation}

For each $t\in\R$, Theorem~\ref{thm:upper} applied at reference activity $\sqrt q\,e^t$ gives a finite threshold radius for every level in $(0,1)$, so by domain monotonicity $\rho_L^f(t)$ increases and $\rho_L^w(t)$ decreases to a common limit $\rho_\eps(t)$. As the supremum of the continuous free densities and the infimum of the continuous wired densities, $\rho_\eps$ is both lower and upper semicontinuous, hence continuous.

Recall that $(P_L^b)'(t)$ is the average of the expected open probabilities over $E_L$. For fixed $k\ge 1$ and $L>k+2$, let $E_L^{\mathrm{int}}$ be the set of edges in $E_L$ at distance at least $k+2$ from $\partial_{\mathrm v}\Lambda_L$. For every $e\in E_L^{\mathrm{int}}$, a lattice isometry maps $e_0$ to $e$ and $\Lambda_k$ into $\Lambda_L$, so domain monotonicity gives $\rho_k^f(t)\le\E\ph_{\Lambda_L,t+\eps U}^b(X_e)\le\rho_k^w(t)$. Since each bond probability lies in $[0,1]$, it follows that
\[
 \left(1-\frac{|E_L\setminus E_L^{\mathrm{int}}|}{|E_L|}\right)\rho_k^f(t)
 \le (P_L^b)'(t)
 \le \rho_k^w(t) + \frac{|E_L\setminus E_L^{\mathrm{int}}|}{|E_L|}.
\]
Because $|E_L\setminus E_L^{\mathrm{int}}|/|E_L|\to 0$ as $L\to\infty$ for fixed $k$, letting $L\to\infty$ and then $k\to\infty$ gives $(P_L^b)'(t)\to\rho_\eps(t)$. Since $0\le(P_L^b)'(t)\le 1$, integrating over any compact interval gives $P_\eps(t)-P_\eps(s)=\int_s^t\rho_\eps(u)\,du$, so $P_\eps'=\rho_\eps$ everywhere. Finally, planar duality exchanges wired open edges with free closed dual edges and transforms $v_e(t)$ into $\sqrt q\exp(-t-\eps U_e)$. Since the negated marks have the same law, passing to the limit gives $\rho_\eps(t)+\rho_\eps(-t)=1$.

\medskip\noindent\textbf{Step 2: Lower bound on the half-width.}
For all sufficiently small $\eps>0$, applying Lemma~\ref{lem:shift-response} to $Y=X_{e_0}$ on $\Lambda_L$, integrating over $[0,t]$ for wired boundary conditions and over $[-t,0]$ for free boundary conditions, and using $\rho_L^f\le\rho_\eps\le\rho_L^w$, we obtain, for every $t>0$,
\begin{equation}\label{eq:width-upper}
\begin{aligned}
 \rho_\eps(t)-\rho_\eps(-t)
 &\le \rho_L^w(t)-\rho_L^f(-t) \\
 &= \Delta_L(\eps) + \int_0^t (\rho_L^w)'(u)\,du + \int_{-t}^0 (\rho_L^f)'(u)\,du \\
 &\le \Delta_L(\eps)+ C_\nu tL/\eps .
\end{aligned}
\end{equation}
At $L=\xi_{a/2}$, the gap satisfies $\Delta_L(\eps)\le a/2$, so by~\eqref{eq:width-upper} a density increase of at least $a$ requires $t\ge a\eps/(2C_\nu\xi_{a/2})$.

\medskip\noindent\textbf{Step 3: Upper bound on the half-width.}
For each $e\in E_L$, choose a lattice isometry mapping $e_0$ to $e$, so that the image of $\Lambda_{3L+3}$ contains $\Lambda_L$. By domain monotonicity and invariance of the mark law under this isometry, the expected open probability of $e$ in $\Lambda_L$ is bounded below by $\rho_{3L+3}^w(0)$ for wired boundary conditions and above by $\rho_{3L+3}^f(0)$ for free boundary conditions. Averaging over $e\in E_L$ gives
\[
 (P_L^w)'(0)\ge\rho_{3L+3}^w(0),\qquad
 (P_L^f)'(0)\le\rho_{3L+3}^f(0).
\]
For $0<t\le 1$, comparing with the right secant slope of $P_L^w$ and the left secant slope of $P_L^f$ at $0$, convexity together with~\eqref{eq:pressure-rate} at $T=1$ gives
\[
 \begin{aligned}
 \rho_\eps(t)&\ge \frac{P_\eps(t)-P_\eps(0)}{t}
 \ge (P_L^w)'(0)-\frac{2C_1}{tL},\\
 \rho_\eps(-t)&\le \frac{P_\eps(0)-P_\eps(-t)}{t}
 \le (P_L^f)'(0)+\frac{2C_1}{tL}.
 \end{aligned}
\]
Subtracting the second inequality from the first gives
\begin{equation}\label{eq:width-lower}
 \rho_\eps(t)-\rho_\eps(-t)\ge\Delta_{3L+3}(\eps)-\frac{4C_1}{tL},
 \qquad 0<t\le 1 .
\end{equation}

Set $v=(a+\Delta_*)/2$ and $L=\lfloor\xi_v/4\rfloor$. Since $\xi_v\to\infty$, we have $3L+3<\xi_v$ and hence $\Delta_{3L+3}(\eps)>v$ for all sufficiently small $\eps>0$. Choosing $K>4C_1/(v-a)$ and evaluating~\eqref{eq:width-lower} at $t=K/L$ (which satisfies $t\le 1$ for small $\eps$) gives $\rho_\eps(t)-\rho_\eps(-t)>a$. Combining this with the lower bound from Step~2 gives
\[
 \frac{a\eps}{2C_\nu\xi_{a/2}}\le\Delta t_a(\eps)\le\frac{C_a}{\xi_v}.
\]
By Theorem~\ref{thm:crossing}, $\xi_{a/2}\asymp\xi_a\asymp\xi_v$, which proves~\eqref{eq:width}. Taking logarithms then gives $\log(1/\Delta t_a)-\log\xi_a=O_a(\log(1/\eps))=o(\log\xi_a)$ by~\eqref{eq:scale}.
\end{proof}

\begingroup
\interlinepenalty=10000
\raggedright
\bibliographystyle{apalike}
\bibliography{Potts_Rounding_References}
\endgroup

\end{document}